\documentclass[11pt,reqno,a4paper]{amsart}

\usepackage[T1]{fontenc}
\usepackage[utf8]{inputenc}
\usepackage{lmodern}
\usepackage[top=25mm,bottom=25mm,left=25mm,right=25mm]{geometry}
\usepackage{microtype}

\usepackage{amsmath,amssymb,amsthm,mathtools,mathrsfs,bm}
\usepackage{booktabs,tabularx,array}
\usepackage{setspace}
\usepackage[shortlabels]{enumitem}
\usepackage{needspace}
\usepackage[many]{tcolorbox}
\usepackage{tikz-cd}
\usetikzlibrary{calc,decorations.pathmorphing,spath3}
\usepackage[dvipsnames]{xcolor}

\tikzset{
  curve/.style={
    settings={#1},
    to path={
      (\tikztostart) .. controls ($(\tikztostart)!\pv{pos}!(\tikztotarget)!\pv{height}!270:(\tikztotarget)$)
      and ($(\tikztostart)!1-\pv{pos}!(\tikztotarget)!\pv{height}!270:(\tikztotarget)$)
      .. (\tikztotarget)\tikztonodes
    }
  },
  settings/.code={\tikzset{quiver/.cd,#1}\def\pv##1{\pgfkeysvalueof{/tikz/quiver/##1}}},
  quiver/.cd,pos/.initial=0.35,height/.initial=0
}
\tikzset{between/.style n args={2}{/tikz/execute at end to={
  \tikzset{spath/split at keep middle={current}{#1}{#2}}
}}}
\tikzset{tail reversed/.code={\pgfsetarrowsstart{tikzcd to}}}
\tikzset{2tail/.code={\pgfsetarrowsstart{Implies[reversed]}}}
\tikzset{2tail reversed/.code={\pgfsetarrowsstart{Implies}}}
\tikzset{no body/.style={/tikz/dash pattern=on 0 off 1mm}}
\tikzcdset{cramped, every arrow/.append style={shorten <=2pt, shorten >=2pt}}

\usepackage[
  colorlinks = true,
  linkcolor  = NavyBlue,
  citecolor  = ForestGreen,
  urlcolor   = NavyBlue,
  unicode,
]{hyperref}
\hypersetup{
  pdftitle  = {An Arithmetic Chevalley--Weil Theorem and Kida Formulas for Higher Algebraic K-Groups},
  pdfauthor = {Zeren Zheng},
}
\usepackage{bookmark}

\newcommand{\et}{\mathrm{\acute{e}t}}
\newcommand{\ab}{\mathrm{ab}}

\newcommand{\cor}{\operatorname{cor}}
\newcommand{\res}{\operatorname{res}}

\DeclareMathOperator{\im}{im}
\DeclareMathOperator{\coker}{coker}
\DeclareMathOperator{\cd}{cd}
\DeclareMathOperator{\ord}{ord}
\DeclareMathOperator{\rk}{rk}
\DeclareMathOperator{\Ext}{Ext}

\DeclareMathOperator{\Hom}{Hom}

\DeclareMathOperator{\Gal}{Gal}
\DeclareMathOperator{\Ind}{Ind}

\DeclareMathOperator{\Irr}{Irr}

\DeclareMathOperator{\Frob}{Frob}

\AtBeginDocument{%
  \setlength{\abovedisplayskip}{10pt plus 3pt minus 2pt}%
  \setlength{\belowdisplayskip}{10pt plus 3pt minus 2pt}%
  \setlength{\abovedisplayshortskip}{6pt plus 2pt}%
  \setlength{\belowdisplayshortskip}{8pt plus 2pt}%
}

\makeatletter
\def\@secnumfont{\bfseries}
\def\@ams@section{\@startsection{section}{1}%
  \z@{1.3\linespacing\@plus.5\linespacing}{.6\linespacing}%
  {\normalfont\large\bfseries\centering}}
\def\@ams@subsection{\@startsection{subsection}{2}%
  \z@{.9\linespacing\@plus.35\linespacing}{.35\linespacing}%
  {\normalfont\normalsize\bfseries}}
\renewcommand{\section}{\Needspace{6\baselineskip}\@ams@section}
\renewcommand{\subsection}{\Needspace{5\baselineskip}\@ams@subsection}
\def\l@subsection{\@tocline{2}{0pt}{2.2pc}{5pc}{}}
\makeatother
\newtheoremstyle{hoshiplain}
  {11pt plus 3pt minus 2pt}
  {11pt plus 3pt minus 2pt}
  {\itshape}
  {\parindent}
  {\bfseries}
  {.}
  {0.65em}
  {\thmname{#1}\thmnumber{ #2}\thmnote{ \normalfont(#3)}}

\newtheoremstyle{hoshidef}
  {11pt plus 3pt minus 2pt}
  {11pt plus 3pt minus 2pt}
  {\normalfont}
  {\parindent}
  {\bfseries}
  {.}
  {0.65em}
  {\thmname{#1}\thmnumber{ #2}\thmnote{ \normalfont(#3)}}

\newtheoremstyle{hoshiremark}
  {10pt plus 3pt minus 2pt}
  {10pt plus 3pt minus 2pt}
  {\normalfont}
  {\parindent}
  {\bfseries}
  {.}
  {0.65em}
  {\thmname{#1}\thmnumber{ #2}\thmnote{ \normalfont(#3)}}

\theoremstyle{hoshiplain}
\newtheorem{maintheorem}{Theorem}

\newtheorem{theorem}{Theorem}[section]
\newtheorem{proposition}[theorem]{Proposition}
\newtheorem{lemma}[theorem]{Lemma}
\newtheorem{corollary}[theorem]{Corollary}

\theoremstyle{hoshidef}

\theoremstyle{hoshiremark}
\newtheorem{remark}[theorem]{Remark}
\newtheorem*{remark*}{Remark}

\numberwithin{equation}{section}

\tcolorboxenvironment{maintheorem}{blanker, breakable=true, lines before break=4, before skip=11pt, after skip=11pt}
\tcolorboxenvironment{theorem}{blanker, breakable=true, lines before break=4, before skip=11pt, after skip=11pt}
\tcolorboxenvironment{proposition}{blanker, breakable=true, lines before break=4, before skip=11pt, after skip=11pt}
\tcolorboxenvironment{lemma}{blanker, breakable=true, lines before break=4, before skip=11pt, after skip=11pt}
\tcolorboxenvironment{corollary}{blanker, breakable=true, lines before break=4, before skip=11pt, after skip=11pt}
\tcolorboxenvironment{definition}{blanker, breakable=true, lines before break=4, before skip=11pt, after skip=11pt}
\tcolorboxenvironment{example}{blanker, breakable=true, lines before break=4, before skip=11pt, after skip=11pt}

\setlist[enumerate]{topsep=6pt plus 2pt minus 1pt,itemsep=4pt plus 1pt minus 1pt,parsep=2pt plus 1pt}
\setlist[itemize]{topsep=6pt plus 2pt minus 1pt,itemsep=4pt plus 1pt minus 1pt,parsep=2pt plus 1pt}

\title[Arithmetic Chevalley--Weil and Kida Formulas]{An Arithmetic Chevalley--Weil Theorem and Kida Formulas for Higher Algebraic $K$-Groups}

\author{Haoyu Ran}
\address{School of Mathematics\\ Nanjing University\\ Nanjing 210093, China}
\email{haoyuran@smail.nju.edu.cn}

\author{Zeren Zheng}
\address{School of Mathematics, Nanjing University, Nanjing 210093, China}
\email{zerenzheng@smail.nju.edu.cn}


\providecommand{\idc}[1]{\mathbf 1_{\{#1\}}}

\providecommand{\sK}{\mathscr{K}}

\providecommand{\sF}{\mathscr{F}}
\providecommand{\sE}{\mathscr{E}}

\providecommand{\one}{\mathbf{1}}

\providecommand{\id}{\mathrm{id}}

\theoremstyle{hoshiplain}

\newtheorem{convention}[theorem]{Convention}

\begin{document}

\begin{abstract}
Let $p>2$ be an odd prime, $q\ge2$ an integer, and $E/F$ a finite Galois $p$-extension of number fields in the rank-zero regime governed by the standard parity condition $(\mathbf P_q)$ (totally real fields with $q$ even, or CM fields with either parity of $q$). Assuming $\mu\big(K_{2q-2}(F_\infty)^{\varepsilon_q}\big)=0$, we establish an arithmetic analogue of the Chevalley--Weil theorem in the representation ring $R_{\mathbb Q_p}(G)$ of $G=\Gal(E_\infty/F_\infty)$ for both the $p$-primary higher even algebraic $K$-groups $K_{2q-2}(\mathcal O_{E_n})\{p\}^{\varepsilon_q}$ and the \'etale wild kernels $WK_{2q-2}^{\et}(E_n)^{\varepsilon_q}$. Viewing the $p$-extension along the cyclotomic $\mathbb Z_p$-tower as an arithmetic analogue of a branched Galois covering of curves, we replace the sheaf of differentials by the relative differential module $\Omega_{\mathcal G/Q}$ and its second fundamental sequence. Coupling this sequence with the Kummer bridge and arithmetic localization sequences produces a single commutative diagram whose snake-lemma analysis yields the Chevalley--Weil representation formula, the numerical Kida formulas for arbitrary finite $p$-groups, and uniform finite-layer control.
\end{abstract}

\maketitle

\vspace*{-4pt}
\tableofcontents

% ============================================================================
\section{Introduction and Main Theorems}\label{sec:intro}
% ============================================================================

In the late 1970s, Kida~\cite{Kid80} and Iwasawa~\cite{Iwa81} discovered an arithmetic Riemann--Hurwitz formula governing the minus $\lambda$-invariants of ideal class groups in a finite $p$-extension $E/F$ of CM fields along the cyclotomic $\mathbb Z_p$-tower:
\begin{equation}\label{eq:intro-kida-class}
\lambda^-(E_\infty) - \delta(E) = [E_\infty : F_\infty]\big(\lambda^-(F_\infty) - \delta(F)\big) + \sum_{w^+ \nmid p,\; \text{split}} \big(e(w^+/v^+) - 1\big),
\end{equation}
analogous to the classical Riemann--Hurwitz formula $2g_Y - 2 = [Y:X](2g_X - 2) + \sum_{P \in Y}(e_P - 1)$ for a finite branched Galois covering $Y\to X$ of smooth projective curves. Four distinct viewpoints have shaped the classical theory of~\eqref{eq:intro-kida-class}: Kida's original proof~\cite{Kid80} via genus theory, Iwasawa's representation-theoretic derivation~\cite{Iwa81} via $\mathbb Z_p[G]$-lattices and Herbrand quotients, Sinnott's analytic proof~\cite{Sin84} via $p$-adic $L$-functions, and Wingberg's symplectic duality framework~\cite{Win85} for $p$-closed number fields (see also~\cite[Chapter~XI, \S 4]{NSW08}).

It is natural to ask for an analogous theory for higher even algebraic $K$-groups $K_{2q-2}(\mathcal O_F)$ ($q \ge 2$) and higher \'etale wild kernels $WK_{2q-2}^{\et}(F)$. By Borel's rank theorem~\cite{Bor74} and Quillen's finiteness results~\cite{Qui72}, the even groups $K_{2q-2}(\mathcal O_F)$ are finite whereas the odd groups $K_{2q-1}(\mathcal O_F)$ carry a positive free rank determined by the archimedean places. At odd primes $p > 2$, Quillen localization~\cite{Qui72} together with the Quillen--Lichtenbaum and norm residue comparison proved by Soul\'e~\cite{So79}, Dwyer--Friedlander~\cite{DF85}, and Voevodsky~\cite[Theorem~6.16]{Voe11} (building on Rost's norm varieties; see~\cite[Theorems~0.1 and~0.3]{HW09}) gives a canonical isomorphism
\begin{equation}\label{eq:intro-soule}
K_{2q-2}(\mathcal O_{F_n})\{p\} \cong H^2_{\et}\big(\mathcal O_{F_n}[1/p], \mathbb Z_p(q)\big)
\end{equation}
for every integer $q \ge 2$. Inside this group sits the higher \'etale wild kernel $WK_{2q-2}^{\et}(F_n)$~\cite{KM00,NQD01}, defined as the kernel of localization to the $p$-adic completions and serving as the higher-weight analogue of the $S_p$-class group. Along the cyclotomic $\mathbb Z_p$-tower $F_\infty/F$, Coates~\cite{Coa72} (for $K_2$) and Ji--Qin~\cite{JQ13} (for general $K_{2q-2}$) established Iwasawa-type growth formulas $\ord_p |K_{2q-2}(\mathcal O_{F_n})\{p\}| = \mu_q(F)p^n + \lambda_q(F)n + \nu_q(F)$ for sufficiently large $n$. Lim~\cite[Theorem~4.2.1]{Lim22} later extended these asymptotic formulas to noncommutative $p$-adic Lie extensions, while at $p=2$ over real quadratic fields Deng and Li~\cite[Theorem~1.2]{DL26} recently computed explicit $\mu$-, $\lambda$-, and $\nu$-invariants (together with an effective lower bound on $n$) for $K_{2m-2}(\mathcal O_{K_n})\{2\}$ ($m\ge 2$ even) via $2$-adic divisibility of Dirichlet $L$-values.

\subsection{Background and comparison with previous works}\label{subsec:comparison}

Several methods have been developed to establish Kida-type formulas for higher $K$-groups and \'etale wild kernels, each illuminating a different aspect of the problem. On the Galois co-descent side, Kolster and Movahhedi~\cite[Theorem~2.11]{KM00} proved Galois co-descent and genus formulas for $WK_{2q-2}^{\et}(F)$ in cyclic extensions of degree $p$ by analyzing the kernel of transfer via Brauer-group cup products, and in~\cite{KM13} they derived Riemann--Hurwitz formulas for the odd eigenspaces of standard Iwasawa modules over $F(\mu_{p^\infty})$ via \'etale cohomology; independently, Nguyen Quang Do~\cite{NQD01} studied the Iwasawa theory and co-descent of higher \'etale wild kernels using Schneider's isomorphism~\cite{Sch79}.

On the analytic side, Han~\cite[Theorem~2]{Han91} extended Sinnott's $p$-adic $L$-function formula~\cite{Sin84} to arbitrary odd characters of prime-to-$p$ order, noting the resulting $K_2$ formula and conjecturing higher $K$-group analogues. Very recently, building on~\cite{DL26}, Deng, Qiu, and Zhang~\cite[Theorem~A]{DQZ26} obtained an analytic proof of Kida's formula for $K_{2m-2}(\mathcal O_{K_n})\{p\}$ ($m \ge 2$ even, $p > 2$) by combining Deligne--Ribet $p$-adic $L$-functions and Han's variation theorem~\cite{Han91} with Wiles's Quillen--Lichtenbaum formula. Their result applies to totally real base fields $F$ and cyclic degree-$p$ extensions $E/F$ linearly disjoint from the cyclotomic $\mathbb Z_p$-tower ($E \cap F_\infty = F$).

On the homological side, Kataoka~\cite[Theorems~1.1 and~1.2]{Kat24} established a derived criterion for perfect complexes $C \in D^{\mathrm{perf}}(\Lambda[G])$ under $\Lambda \otimes^{\mathbf L}_{\Lambda[G]} C$ that directly accommodates arbitrary finite $p$-groups without reducing to cyclic degree-$p$ steps, recovering Kida's formula for $p$-ramified modules and CM minus components. From a noncommutative viewpoint, Lim~\cite[Theorems~4.1 and~4.3]{Lim21} also derived Kida's formula from Howson's rank formula in $p$-adic Lie extensions (and explored the $\mu \neq 0$ regime conditionally under the $\mathfrak M_H(G)$-conjecture).

In the present paper we take a complementary algebraic approach centered on Neukirch--Schmidt--Wingberg's relative differential module $\Omega_{\mathcal G/Q}$ and its second fundamental sequence~\cite[Chapter~V, \S 6]{NSW08}. Rather than relying on $p$-adic $L$-functions~\cite{Sin84,Han91,DQZ26}, classifying $\mathbb Z_p[G]$-lattices in degree-$p$ steps~\cite{Iwa81}, or passing to derived Selmer complexes~\cite{Kat24}, we work in the \emph{rank-zero regime} where the relevant Borel rank $r_q^\circ(F)$ of \S\ref{subsec:parity} vanishes (the standard parity condition $(\mathbf P_q)$). Outside this regime---for instance when $F$ is totally real and $q$ is odd---the $p$-ramified Iwasawa module acquires positive $\Lambda$-rank and the Bockstein sequence retains a nontrivial divisible subgroup, whereas under $(\mathbf P_q)$ the finite-layer $K$-groups match the $\Gamma_n$-coinvariants of a torsion $\Lambda$-module at every layer. Within this rank-zero setting, our framework extends~\cite[Theorem~A]{DQZ26} in four directions: it handles both totally real fields with $q$ even (Case~\textup{(I)}) and CM fields with either parity of $q \ge 2$ (Case~\textup{(II)}), treats $K_{2q-2}$ and $WK_{2q-2}^{\et}$ simultaneously in one diagram, applies directly to arbitrary finite Galois $p$-groups $G$ without assuming $E \cap F_\infty = F$ (while also offering a self-contained central chief series reduction in \S\ref{subsec:p-induction}), and lifts the numerical $\lambda$-comparison to an arithmetic Chevalley--Weil representation formula in $R_{\mathbb Q_p}(G)$ accompanied by uniform finite-layer Galois control.

\newpage
\subsection{Main results}\label{subsec:main-results}

\begin{maintheorem}[Chevalley--Weil Decomposition, Kida Formulas, and Integral Control]\label{thm:C}
Let $p>2$ be an odd prime, $q\ge2$ an integer, and $E/F$ a finite Galois $p$-extension of number fields (not necessarily linearly disjoint from $F_\infty/F$), with $G:=\Gal(E_\infty/F_\infty)$. Assume we are in one of the following two rank-zero regimes $(\mathbf P_q)$:
\begin{itemize}
\item \textbf{Case~\textup{(I)} (totally real, $q$ even):} $F$ is totally real and $q$ is even (then $E$ is automatically totally real since $[E:F]$ is odd). Here $F_\infty^\circ:=F_\infty$ and $E_\infty^\circ:=E_\infty$.
\item \textbf{Case~\textup{(II)} (CM):} $F$ is a CM field with maximal totally real subfield $F^+$, and $E=E^+F$ is a CM extension arising from a Galois $p$-extension $E^+/F^+$ (equivalently, $E/F^+$ is Galois and complex conjugation $J$ lies in the center of $\Gal(E/F^+)$, so $J$ commutes with $G\cong\Gal(E_\infty^+/F_\infty^+)$). Here $F_\infty^\circ:=F_\infty^+$ and $E_\infty^\circ:=E_\infty^+$.
\end{itemize}
Writing $(-)^{\varepsilon_q}$ for the $\psi_q^\circ$-isotypic component (\S\ref{subsec:characters}), namely the full $p$-primary group in Case~\textup{(I)} and the $(J=(-1)^q)$-eigenspace in Case~\textup{(II)} \textup{(}character $1$ for $q$ even and $\chi_{F/F^+}$ for $q$ odd\textup{)}, assume $\mu\big(K_{2q-2}(F_\infty)^{\varepsilon_q}\big)=0$. Then:
\begin{enumerate}[label=\textup{(\roman*)}]
\item \textbf{Arithmetic Chevalley--Weil decomposition.} Both $\mu\big(K_{2q-2}(E_\infty)^{\varepsilon_q}\big)=0$ and $\mu\big(WK_{2q-2}^{\et}(E_\infty)^{\varepsilon_q}\big)=0$ hold, and in the representation ring $R_{\mathbb Q_p}(G)$ of $G=\Gal(E_\infty/F_\infty)$ one has
\begin{equation}\label{eq:thmC-cw}
\begin{aligned}
\big[\mathcal K_{2q-2}(E_\infty)^{\varepsilon_q}\otimes_{\mathbb Z_p}\mathbb Q_p\big]
&=\Big(\lambda\big(K_{2q-2}(F_\infty)^{\varepsilon_q}\big)-\delta_q(F)\Big)\,\pi_G+\delta_q(F)\,\pi_1 \\
&\qquad+\sum_{\substack{v\in S_{\mathrm{fin}}(F_\infty^\circ)\setminus S_p(F_\infty^\circ)\\ \delta_{1-q,v}^\circ=1}}\pi'_v,
\end{aligned}
\end{equation}
where $\pi_G$ is the regular representation, $\pi_1$ the trivial one, and $\pi'_v:=[\Ind_{T_{w/v}}^G(\pi_{T_{w/v}}-\mathbf 1_{T_{w/v}})]=\pi_G-[\Ind_{T_{w/v}}^G\mathbf 1_{T_{w/v}}]$. For an absolutely irreducible representation $V\in\Irr(G)$ over $\overline{\mathbb Q}_p$ its multiplicity equals
\begin{equation}\label{eq:thmC-mult}
\begin{aligned}
\mu_V&=\Big(\lambda\big(K_{2q-2}(F_\infty)^{\varepsilon_q}\big)-\delta_q(F)\Big)\dim V+\delta_q(F)\,\mu_V(\mathbf 1_G) \\
&\qquad+\sum_{\substack{v\in S_{\mathrm{fin}}(F_\infty^\circ)\setminus S_p(F_\infty^\circ)\\ \delta_{1-q,v}^\circ=1}}\big(\dim V-\dim V^{T_{w/v}}\big).
\end{aligned}
\end{equation}
\item \textbf{Kida formulas.} The arithmetic $\lambda$-invariants satisfy
\begin{align}
\lambda\big(K_{2q-2}(E_\infty)^{\varepsilon_q}\big)-\delta_q(E)
  &= [E_\infty:F_\infty]\Big(\lambda\big(K_{2q-2}(F_\infty)^{\varepsilon_q}\big)-\delta_q(F)\Big)\nonumber\\
  &\quad +\sum_{w\nmid p}\delta_{1-q,v}^\circ\big(e(w/v)-1\big),\label{eq:thmC-kida}\\
\lambda\big(WK_{2q-2}^{\et}(E_\infty)^{\varepsilon_q}\big)-\delta_q(E)
  &= [E_\infty:F_\infty]\Big(\lambda\big(WK_{2q-2}^{\et}(F_\infty)^{\varepsilon_q}\big)-\delta_q(F)\Big)\nonumber\\
  &\quad +\sum_{w\nmid p}\delta_{1-q,v}^\circ\big(e(w/v)-1\big)
   +\sum_{w\mid p}\delta_{1-q,v}^\circ\big(d(w/v)-1\big),\label{eq:thmC-kidawk}
\end{align}
where $w$ runs over finite places of $E_\infty^\circ$ above $v$ of $F_\infty^\circ$, $d(w/v):=[E_{\infty,w}^\circ:F_{\infty,v}^\circ]=|G_w|$ is the local degree in the tower (the stabilized product $e_nf_n$), and at every ramified non-$p$ place $w\mid v$ ($e(w/v)>1$) the weight $\delta_{1-q,v}^\circ$ simplifies to
\[
\delta_{1-q,v}^\circ =
\begin{cases}
1, & \text{Case~\textup{(I)}, or Case~\textup{(II)} with $q$ even},\\
1, & \text{Case~\textup{(II)} with $q$ odd and $v$ splits in $F_\infty/F_\infty^+$},\\
0, & \text{otherwise},
\end{cases}
\]
whereas at $p$-adic places $w\mid p$ the character condition $\delta_{1-q,v}^\circ=\one_{\eta_q^\circ|_{\Delta_v^\circ}=\theta|_{\Delta_v^\circ}}$ is retained in all cases.
\item \textbf{Uniformly bounded control.} Let $F_{n_0}:=E\cap F_\infty$ and $E_n:=EF_n$, so that $\Gal(E_n/F_n)\cong G$ for every $n\ge n_0$ (after synchronizing the towers via Convention~\ref{conv:sync}, $n_0=0$). For every $n\ge n_0$, the restriction map
\[
j_n:K_{2q-2}(\mathcal O_{F_n})\{p\}^{\varepsilon_q}\longrightarrow K_{2q-2}(\mathcal O_{E_n})\{p\}^{\varepsilon_q,\,G}
\]
has kernel and cokernel uniformly bounded in order independently of $n$; more precisely
\[
|\ker j_n|\le |G^{\ab}|^{\delta_q(F)},\qquad
|\coker j_n|\le \big(|G^{\ab}|\,|H_2(G,\mathbb Z_p)|\big)^{\delta_q(F)}\prod_{\substack{v\nmid p\\ \delta_{1-q,v}^\circ=1}} e(w/v).
\]
In particular $j_n$ is injective for all $n$ when $\delta_q(F)=0$, and an isomorphism for all $n$ when, moreover, $E/F$ is unramified outside $p$. \textup{(}As noted in Remark~\ref{rem:mu-free-control}, part~\textup{(iii)} remains valid under $(\mathbf P_q)$ alone, without assuming $\mu\big(K_{2q-2}(F_\infty)^{\varepsilon_q}\big)=0$.\textup{)}
\end{enumerate}
\end{maintheorem}

\subsection{Analogy and strategy}\label{subsec:analogy-strategy}

For a finite branched Galois covering $Y\to X$ of smooth projective curves over $\mathbb C$ with Galois group $G$, let $I_P\le G$ denote the cyclic inertia group of order $e_P$ at a point of $Y$ above $P\in X$, and $\chi_P:I_P\hookrightarrow\mathbb C^\times$ its faithful character on a local uniformizer. In $R_{\mathbb C}(G)\otimes\mathbb Q$, the classical Chevalley--Weil formula determines the $G$-module structure of the space $\Gamma(Y,\Omega^1_Y)$ of global holomorphic differentials:
\[
\big[\Gamma(Y,\Omega^1_Y)\big] = (g_X - 1)\,\pi_G + \pi_1 + \sum_{P\in X} \Ind_{I_P}^G\!\left(\sum_{k=1}^{e_P-1}\Big(1 - \frac{k}{e_P}\Big)\chi_P^k\right),
\]
whose dimension count yields $g_Y - 1 = [Y:X](g_X - 1) + \frac{1}{2}\sum_{Q\in Y}(e_Q - 1)$, i.e.\ the Riemann--Hurwitz formula $2g_Y - 2 = [Y:X](2g_X - 2) + \sum_{Q\in Y}(e_Q - 1)$. In Iwasawa theory, the cyclotomic $\mathbb Z_p$-tower $F_\infty/F$ plays the role of the base curve $X$, and a finite Galois $p$-extension $E_\infty/F_\infty$ with group $G=\Gal(E_\infty/F_\infty)$ (synchronized as in Convention~\ref{conv:sync}) plays the role of the branched covering $Y\to X$.

To realize this geometric analogy for higher even algebraic $K$-groups $K_{2q-2}(\mathcal O_{F_n})\{p\}^{\varepsilon_q}$ and \'etale wild kernels, our proof proceeds in four steps around the relative differential module $\Omega_{\mathcal G/Q}$ and its second fundamental sequence (Proposition~\ref{prop:diff-sfs}, developed after the preliminaries of \S\ref{sec:notation}--\ref{sec:diff}):
\begin{enumerate}[label=\textup{(\arabic*)}]
\item \emph{Cyclotomic layer, Kummer bridge, and adjoint (\S\ref{sec:bridge}).} Combining Quillen localization, the Bockstein sequence, and Hochschild--Serre along $\sK_\infty/\sK_n$ identifies $\big(K_{2q-2}(\mathcal O_{K_n})\{p\}^{\varepsilon_q}\big)^*$ at every finite layer with the $\mathbb Z_p$-torsion part of $(e_q^\circ X_{S_p,\sK_\infty}(p)^{\ab})(-q)_{\Gamma_n}$ (Theorem~\ref{thm:bridge}). Under $(\mathbf P_q)$, this makes cyclotomic control along $F_\infty/F_n$ an exact isomorphism, equates the arithmetic $\lambda$- and $\mu$-invariants with those of $e_q^\circ X_{S_p,\sK_\infty}(p)^{\ab}$, and identifies the corestriction limit $\mathcal K_{2q-2}(K_\infty)^{\varepsilon_q}$ with the Iwasawa adjoint $\alpha(T)$ (Corollary~\ref{cor:adjoint}).
\item \emph{Relative layer and freeness of $e_q^\circ\Omega_G$ (\S\ref{sec:generator}--\ref{sec:local}).} For $X_{S,\sF_\infty}(p)\twoheadrightarrow G$ with kernel $X_{S,\sE_\infty}(p)$, the second fundamental sequence $0\to X_{S,\sE_\infty}(p)^{\ab}\to\Omega_G\to I_G\to0$ replaces the sheaf of differentials, with commuting $\Delta^\circ$- and $\Gamma$-actions constructed via profinite Schur--Zassenhaus splitting. Under $(\mathbf P_q)$ and $\mu=0$, a compact $\Ext$ criterion and topological Nakayama prove that $e_q^\circ\Omega_G\cong\mathbb Z_p[G]^{m_q}$ is free of rank $m_q=\lambda\big(K_{2q-2}(F_\infty)^{\varepsilon_q}\big)+s_q^\circ(F)$ (Theorem~\ref{thm:free}), while \S\ref{sec:local} computes the local tame inertia modules in $e_q^\circ\mathrm{Loc}(E)$ (Proposition~\ref{prop:5.2}).
\item \emph{The big diagrams, Chevalley--Weil, Kida, and finite-layer control (\S\ref{sec:bigdiag}).} Gluing~\eqref{eq:ses-rankzero} to the integral inertia sequence~\eqref{eq:inertia} for $E$ yields the Iwasawa-level diagram~\eqref{eq:bigdiag-glue}; tensoring with $\mathbb Q_p$ and incorporating Poitou--Tate localization~\eqref{eq:PT} produces the arithmetic Chevalley--Weil formula~\eqref{eq:thm53-cw} (Theorem~\ref{thm:5.3}) and, by dimension count, the numerical Kida formulas~\eqref{eq:kida}--\eqref{eq:kidawk} (Corollary~\ref{cor:kida}). Passing to $G$-coinvariants yields the two-row ladder~\eqref{eq:bigdiag-coinv}, whose snake-lemma sequence~\eqref{eq:snake-betaSp} combines with the abstract quasi-isomorphism descent of Lemma~\ref{lem:iwasawa-descent} to give the uniform finite-layer control bounds~\eqref{eq:kerbound-diag} (Corollary~\ref{cor:control-diag}; see Remark~\ref{rem:mu-free-control} for the $\mu$-free sharpening).
\item \emph{Inductive argument for arbitrary finite $p$-extensions (\S\ref{subsec:p-induction}).} Complementing the direct proof for general $G$, \S\ref{subsec:p-induction} also gives a self-contained inductive reduction of the numerical Kida formulas~\eqref{eq:kida}--\eqref{eq:kidawk} from arbitrary finite Galois $p$-groups $G$ to the cyclic degree-$p$ case. Decomposing $G$ along a central chief series $\{1\}=N_0\triangleleft\cdots\triangleleft N_k=G$ yields a tower $F_\infty=K_\infty^{(0)}\subset\cdots\subset K_\infty^{(k)}=E_\infty$ of cyclic degree-$p$ steps, in which each intermediate field $K_\infty^{(i)}$ inherits $(\mathbf P_q)$ and $\mu=0$ step-by-step via Theorem~\ref{thm:free} (Lemma~\ref{lem:p-induction-prep}\textup{(i)}). Substituting the inductive formula for $L_\infty/F_\infty$ ($L_\infty:=K_\infty^{(k-1)}$) into the cyclic degree-$p$ step $E_\infty/L_\infty$ and applying the fiber local-degree identity~\eqref{eq:fiber-identity} (Lemma~\ref{lem:p-induction-prep}\textup{(ii)}) then recovers~\eqref{eq:kida}--\eqref{eq:kidawk} for all finite $p$-extensions (Proposition~\ref{prop:p-induction}).
\end{enumerate}

% ============================================================================

\section{Notation, Module Categories, and Global Preliminaries}\label{sec:notation}
% ============================================================================

Throughout, $p$ is a fixed odd prime and $q\ge2$ is an integer. All Galois cohomology is continuous, with compact or discrete coefficients as appropriate. All homology and cohomology groups of profinite groups are continuous.

\subsection{Number fields, towers, Galois groups, and duality conventions}\label{subsec:fields}

Let $F/\mathbb Q$ be a number field with ring of integers $\mathcal O_F$, $r_1(F)$ real embeddings, and $r_2(F)$ complex pairs. Write $S_p(F)$ and $S_\infty(F)$ for the $p$-adic and archimedean places of $F$; for a finite place set $S\supseteq S_p(F)\cup S_\infty(F)$ let $S(L)$ denote the places of an algebraic extension $L/F$ above $S$, $\mathcal O_{L,S}=\mathcal O_L[1/S]$, and $L_S$ the maximal extension of $L$ unramified outside $S$.

Let $F_\infty=\bigcup_{n\ge0}F_n$ be the cyclotomic $\mathbb Z_p$-extension of $F$, with $\Gamma=\Gal(F_\infty/F)\cong\mathbb Z_p$, topological generator $\gamma_0$, $\Gamma_n=\Gal(F_\infty/F_n)=\Gamma^{p^n}$, and $\omega_n:=\gamma_0^{p^n}-1$. Put $\Lambda:=\mathbb Z_p[[\Gamma]]\cong\mathbb Z_p[[T]]$ via $\gamma_0\mapsto1+T$. For an algebraic extension $L/F$ we set $L_n:=LF_n$ when the tower is clear from context, and $L_\infty:=\bigcup_n L_n$.

\begin{convention}[Synchronization]\label{conv:sync}
Let $E/F$ be a finite Galois $p$-extension and set $F_{n_0}:=E\cap F_\infty$. Replacing $F$ by its finite layer $F_{n_0}$ synchronizes both the Galois groups and the Iwasawa modules as follows:
\begin{enumerate}[label=\textup{(\roman*)}]
\item \emph{Galois groups and ramification set.} We assume from now on that $E\cap F_\infty=F$ \textup{(}by replacing $F$ with $F_{n_0}$\textup{)}. Then $E_n:=EF_n$ satisfies $E_n\cap F_\infty=F_n$ for every $n\ge0$, and
\[
\Gal(E_\infty/F)\cong G\times\Gamma,\qquad
G:=\Gal(E_\infty/F_\infty)\cong\Gal(E/F),
\]
with $|G|=p^k$. Enlarging $S$ if necessary, we also assume $S\supseteq S_p(F)\cup S_\infty(F)\cup S_{\mathrm{ram}}(E/F)$.
\item \emph{Iwasawa modules and invariants.} Passing from $F$ to $F_{n_0}$ replaces $\Gamma$ by the open subgroup $\Gamma_{n_0}=\Gamma^{p^{n_0}}$ and $\Lambda$ by $\Lambda_{n_0}:=\mathbb Z_p[[\Gamma_{n_0}]]$. Viewing a finitely generated $\Lambda$-module as a $\Lambda_{n_0}$-module multiplies its $\Lambda$-rank and its $\mu$-invariant by $p^{n_0}$, while leaving its $\lambda$-invariant and the vanishing condition $\mu=0$ unchanged \textup{(}and preserving the commuting $G$-module structure\textup{)}.
\end{enumerate}
\end{convention}

Throughout, let $K\in\{F,E\}$ and put $\sK:=K(\mu_p)$, $\sK_n:=K_n(\mu_p)$, and $\sK_\infty:=\bigcup_n\sK_n$ (so $\sF=F(\mu_p)$, $\sE=E(\mu_p)$, $\sF_n=F_n(\mu_p)$, $\sE_n=E_n(\mu_p)$, and $\sF_\infty=\bigcup_n\sF_n$, $\sE_\infty=\bigcup_n\sE_n$). Set
\[
\Delta:=\Gal(\sF/F)\cong\Gal(\sF_\infty/F_\infty),\qquad d:=|\Delta|\mid(p-1).
\]
Since $|G|=p^k$ is prime to $d=|\Delta|$, one has $E_\infty\cap\sF_\infty=F_\infty$ and $\Gal(\sE_\infty/F_\infty)\cong\Delta\times G$. In the CM case we also have $\Gal(\sE_\infty/F_\infty^+)\cong\widetilde\Delta\times G$ with $\widetilde\Delta=\Delta\times\langle c\rangle$, where $c$ is complex conjugation (acting as $-1$ on $\mu_{p^\infty}$ and as the nontrivial element $J\in\Gal(F/F^+)$ on $F$).

The field inclusions and Galois groups are summarized by the following diagram (drawn in Case~\textup{(I)}; in Case~\textup{(II)} replace $F,E$ by $F^+,E^+$ and $\Delta$ by $\widetilde\Delta$):
\[
\begin{tikzpicture}[
  x=4.6em, y=4.6em,
  commutative diagrams/every diagram,
  every node/.style={commutative diagrams/every cell, inner sep=0.35em},
  every edge/.style={commutative diagrams/every arrow, shorten <=3pt, shorten >=3pt}
]
  \node (FS)   at (1,4) {$\sF_S(p)=\sE_S(p)$};
  \node (Einf) at (3,3) {$\sE_\infty$};
  \node (Finf) at (2,2) {$\sF_\infty$};
  \node (Ebot) at (4,2) {$E_\infty$};
  \node (Fcal) at (1,1) {$\sF$};
  \node (Fmid) at (3,1) {$F_\infty$};
  \node (Fbot) at (2,0) {$F$};

  \path (FS)                   edge node[swap, auto] {$X_{S,\sF_\infty}(p)$} (Finf);
  \path ([xshift=2pt]FS.east)  edge[out=2, in=126, looseness=0.95] node[auto] {$X_{S,\sE_\infty}(p)$} (Einf);
  \path (Einf)                 edge node[swap, auto] {$G$} (Finf);
  \path (Einf)                 edge node[auto] {$\Delta$} (Ebot);
  \path (Finf)                 edge node[swap, auto] {$\Gamma$} (Fcal);
  \path (Finf)                 edge node[auto] {$\Delta$} (Fmid);
  \path (Ebot)                 edge node[auto] {$G$} (Fmid);
  \path (Fcal)                 edge node[swap, auto] {$\Delta$} (Fbot);
  \path (Fmid)                 edge node[auto] {$\Gamma$} (Fbot);
\end{tikzpicture}
\]
For any algebraic extension $L/\mathbb Q$ and finite place set $S\supseteq S_p(L)\cup S_\infty(L)$ we distinguish three Galois groups:
\begin{equation}\label{eq:hierarchy}
X_{S,L}:=\Gal(L_S/L),\qquad
X_{S,L}(p):=\Gal(L_S(p)/L),\qquad
X_{S,L}(p)^{\ab}:=\Gal(M_S(L)/L),
\end{equation}
where $L_S(p)$ is the maximal $S$-ramified pro-$p$ extension of $L$ (so $X_{S,L}(p)$ is the maximal pro-$p$ quotient of $X_{S,L}$), and $M_S(L)$ is the maximal abelian pro-$p$ extension of $L$ unramified outside $S$ with topological abelianization: the subscripts encode the ramification set $S$ and base field $L$, $(p)$ marks the maximal pro-$p$ quotient, and $^{\ab}$ marks abelianization. Here $\sF_S(p)=\sE_S(p)$ is the maximal $S$-ramified pro-$p$ extension of $\sF$, and the two upper edges of the diagram denote
\[
X_{S,\sF_\infty}(p)=\Gal(\sF_S(p)/\sF_\infty),\qquad
X_{S,\sE_\infty}(p)=\Gal(\sF_S(p)/\sE_\infty),
\]
so that $X_{S,\sE_\infty}(p)\trianglelefteq X_{S,\sF_\infty}(p)$ and $X_{S,\sF_\infty}(p)/X_{S,\sE_\infty}(p)\cong\Gal(\sE_\infty/\sF_\infty)=G$, with abelianizations $X_{S,\sF_\infty}(p)^{\ab}$ and $X_{S,\sE_\infty}(p)^{\ab}$ (and $X_{S_p,\sF_\infty}(p)^{\ab}$, $X_{S_p,\sE_\infty}(p)^{\ab}$ at $S=S_p$). The diagram displays the three Galois directions used throughout the paper: the cyclotomic $\Gamma$-extensions $\sF_\infty/\sF$ and $F_\infty/F$, the prime-to-$p$ auxiliary $\Delta$-extensions $\sF/F$, $\sF_\infty/F_\infty$, and $\sE_\infty/E_\infty$, and the relative $p$-extension $\sE_\infty/\sF_\infty$ with group $G$, which defines the epimorphism $X_{S,\sF_\infty}(p)\twoheadrightarrow G$ with kernel $X_{S,\sE_\infty}(p)$ studied in \S\ref{sec:generator}.

For a $\Lambda$-module $M$ write $M^\iota$ for $M$ with the $\Gamma$-action inverted by $\gamma_0\mapsto\gamma_0^{-1}$, and $M(k):=M\otimes_{\mathbb Z_p}\mathbb Z_p(k)$. Put $D_p:=\mathbb Q_p/\mathbb Z_p$ and $D_p(k):=(\mathbb Q_p/\mathbb Z_p)(k)$. For a compact $\mathbb Z_p$-module $M$ we write $M^*:=\Hom_{\mathrm{cont}}(M,D_p)$ with the contragredient action, and for a finite-dimensional $\mathbb Q_p$-vector space $V$ we write $V^\vee:=\Hom_{\mathbb Q_p}(V,\mathbb Q_p)$. For a finitely generated $\Lambda$-module $M$ we denote by $T_\Lambda(M)$ its maximal $\Lambda$-torsion submodule and by $T_{\mathbb Z_p}(M)$ its $\mathbb Z_p$-torsion submodule; when $T$ is finitely generated and $\Lambda$-torsion we put $\alpha(T):=\Ext^1_\Lambda(T,\Lambda)^\iota$ (the Iwasawa adjoint).

\subsection{Characters, the idempotent \texorpdfstring{$e_q^\circ$}{e\_q\^o}, and local indicators}\label{subsec:characters}

We use one unified notation to treat the two parity cases. Put $F^\circ:=F$ in Case~\textup{(I)} (the totally real case), and $F^\circ:=F^+$ in Case~\textup{(II)} (the CM case, where $E=E^+F$); correspondingly put $E^\circ:=E$ or $E^\circ:=E^+$, $F_\infty^\circ:=F_\infty$ or $F_\infty^+$, and $E_\infty^\circ:=E_\infty$ or $E_\infty^+$. Then $F^\circ$ is totally real and $\sF_\infty=F F_\infty^\circ(\mu_p)$; set
\[
\Delta^\circ:=\Gal(\sF_\infty/F_\infty^\circ).
\]
In Case~\textup{(I)}, $\Delta^\circ=\Delta$ has order $d\mid(p-1)$; in Case~\textup{(II)}, $\Delta^\circ=\widetilde\Delta=\Delta\times\langle c\rangle$ has order $2d$, where $c\in\widetilde\Delta$ is complex conjugation. Factor the $p$-adic cyclotomic character on $G_{\mathbb Q}$ as $\chi_{\mathrm{cyc}}=\omega\cdot\langle\cdot\rangle$ into its Teichm\"uller factor $\omega$ (of order $p-1$) and its principal part; set $\theta:=\omega|_{\Delta^\circ}$ (so $\theta(c)=-1$ in Case~\textup{(II)}). Let $\chi_{F/F^+}$ be the quadratic character of $F/F^+$ (extended to $\widetilde\Delta$ by $\chi_{F/F^+}(c)=-1$ and $\chi_{F/F^+}|_\Delta=1$). Define the character $\eta_q^\circ$ of $\Delta^\circ$ by
\begin{equation}\label{eq:eta}
\eta_q^\circ:=\begin{cases}
\theta^q, & \text{Case \textup{(I)}: } F \text{ totally real},\\
\theta^q, & \text{Case \textup{(II)}: } F \text{ CM},\ q \text{ even},\\
\theta^q\,\chi_{F/F^+}, & \text{Case \textup{(II)}: } F \text{ CM},\ q \text{ odd}.
\end{cases}
\end{equation}
Then $\eta_q^\circ|_{\Delta}=\theta^q|_{\Delta}$ and $\eta_q^\circ(c)=1$ in Case~\textup{(II)} for both parities; we say that $\eta_q^\circ$ is \emph{even}. The corresponding orthogonal idempotent in $\mathbb Z_p[\Delta^\circ]$ (which is integral because $p\nmid|\Delta^\circ|\mid2(p-1)$) is
\begin{equation}\label{eq:eeta}
e_q^\circ:=\frac{1}{|\Delta^\circ|}\sum_{\sigma\in\Delta^\circ}(\eta_q^\circ(\sigma))^{-1}\sigma
=\begin{cases}
e_q:=\dfrac{1}{d}\sum_{\sigma\in\Delta}\theta^{-q}(\sigma)\sigma, & \text{Case \textup{(I)}},\\[6pt]
e_q\,\dfrac{1+c}{2}\in\mathbb Z_p[\widetilde\Delta], & \text{Case \textup{(II)}}.
\end{cases}
\end{equation}
Set also the dual cohomology character
\begin{equation}\label{eq:psi}
\psi_q^\circ:=\theta^q(\eta_q^\circ)^{-1}=
\begin{cases}
1,&\text{Case \textup{(I)} with $q$ even, or Case \textup{(II)} with $q$ even},\\
\chi_{F/F^+},&\text{Case \textup{(II)} with $q$ odd},
\end{cases}
\end{equation}
so that $\theta^q(\psi_q^\circ)^{-1}=\eta_q^\circ$. For any $\Delta^\circ$-module $M$, we project the compact Iwasawa modules by $e_q^\circ$ and the arithmetic cohomology groups and Borel rank to the $\psi_q^\circ$-isotypic component
\begin{equation}\label{eq:paritymark}
M^{\varepsilon_q}:=e_{\psi_q^\circ}M=
\begin{cases}
M^\Delta, & \text{Case~\textup{(I)}, or Case~\textup{(II)} with $q$ even ($\psi_q^\circ=1$)},\\[2pt]
(M^\Delta)^{J=-1}, & \text{Case~\textup{(II)} with $q$ odd ($\psi_q^\circ=\chi_{F/F^+}$)}.
\end{cases}
\end{equation}
Thus $(-)^{\varepsilon_q}$ is the $\Delta$-invariant part (the full $p$-primary group after prime-to-$p$ descent) in Case~\textup{(I)} and the $(J=(-1)^q)$-eigenspace inside the $\Delta$-invariants in Case~\textup{(II)}, since $\psi_q^\circ|_\Delta=1$ and $\psi_q^\circ(c)=(-1)^q$. The necessity of using $e_q^\circ$ on the Iwasawa side and $\psi_q^\circ$ on the cohomology side is the character pairing of Theorem~\ref{thm:bridge}\textup{(i)}. For any finite place $v$ of $F_\infty^\circ$ write $\Delta_v^\circ\subseteq\Delta^\circ$ for its decomposition subgroup in $\sF_\infty/F_\infty^\circ$, and define
\begin{equation}\label{eq:indicators}
\begin{aligned}
\delta_q(F) &:= \one_{\eta_q^\circ=1},\qquad \delta_{1-q,0}^\circ := \one_{\eta_q^\circ=\theta},\\
\delta_{1-q,v}^\circ &:= \one_{\eta_q^\circ|_{\Delta_v^\circ}=\theta|_{\Delta_v^\circ}},
\end{aligned}
\end{equation}
and, for a finite place set $S\supseteq S_p\cup S_\infty$,
\[
s_q^\circ(F):=\sum_{v\in S_{\mathrm{fin}}(F_\infty^\circ)\setminus S_p(F_\infty^\circ)}\delta_{1-q,v}^\circ,\qquad
c_p^\circ(F):=\sum_{v\in S_p(F_\infty^\circ)}\delta_{1-q,v}^\circ,
\]
with the same definitions for $E$ (over $E_\infty^\circ$). Note that $\delta_q(E)=\delta_q(F)$ since $p\nmid|\Delta^\circ|$, and in Case~\textup{(I)} we have $\delta_{1-q,v}^\circ=\delta_{1-q,v}:=\one_{\theta^{1-q}|_{\Delta_v}=1}$ and $s_q^\circ(F)=s_q(F)$. Both sums are finite because every finite place is finitely decomposed in a cyclotomic tower ($F_\infty^\circ/F^\circ$): at a non-$p$ place this follows from the nontrivial image of Frobenius (its norm is a positive integer $\neq1$); at $p$ it follows from the openness of the local cyclotomic image.

The family of character idempotents forms a complete system of orthogonal idempotents in $\mathbb Z_p[\Delta^\circ]$; the projections $e_q^\circ$ are exact endofunctors of the category of $\Delta^\circ$-modules, and $\mathbb Q_p[\Delta^\circ]$ is semisimple by Maschke's theorem. We do not use any semisimplicity assertion for the order $\mathbb Z_p[\Delta^\circ]$ itself. On a module with trivial $\Delta^\circ$-action the idempotent $e_q^\circ$ acts by the scalar $\delta_q(F)\in\{0,1\}$.

\subsection{Abelianizations, cohomology, and \texorpdfstring{$K(\pi,1)$}{K(pi,1)}-descent}\label{subsec:galois-iwasawa}

In the notation of \S\ref{subsec:fields}, $X_{S,\sK_\infty}(p)^{\ab}$ and $X_{S_p,\sK_\infty}(p)^{\ab}$ ($K\in\{F,E\}$) carry the superscript $^{\ab}$ and are \emph{abelian by definition}, so expressions such as $e_q^\circ X_{S,\sK_\infty}(p)^{\ab}$, $T_\Lambda(X_{S,\sK_\infty}(p)^{\ab})$, or $(e_q^\circ X_{S_p,\sK_\infty}(p)^{\ab})(-q)$ are legitimate $\Lambda$-module expressions. The non-abelian pro-$p$ groups $X_{S,\sF_\infty}(p)$, $X_{S,\sE_\infty}(p)$, and $X_{S_p,\sK_\infty}(p)$ enter only through their augmentation ideals and the relative differential module of \S\ref{sec:diff}--\ref{sec:generator}.

When $\mu_p\subset L$ (e.g.\ for $L=\sK_n$), the $K(\pi,1)$-property at $p$~\cite[Chapter~X, pp.~599--600, and Corollary~10.4.9]{NSW08} gives $H^i_{\et}(\mathcal O_{L,S},\mathbb Z_p(q))\cong H^i(X_{S,L},\mathbb Z_p(q))\cong H^i(X_{S,L}(p),\mathbb Z_p(q))$. For general $K_n$ we use the full group $X_{S,K_n}$ and prime-to-$p$ descent via Hochschild--Serre~\cite[Corollary~2.4.2]{NSW08}: $H^i_{\et}(\mathcal O_{K_n,S},\mathbb Z_p(q))\cong H^i(X_{S,\sK_n},\mathbb Z_p(q))^\Delta$. In particular one must not replace $X_{S,K_n}$ by $X_{S,K_n}(p)$ without $\mu_p\subset K_n$: the pro-$p$ quotient loses the prime-to-$p$ part of the cyclotomic character and in general need not have $p$-cohomological dimension two (whereas $\cd_p X_{S,\sK_n}\le2$ by~\cite[Proposition~8.3.18]{NSW08}; for instance, for $F_n=\mathbb Q$, $p=37$, and $q=32$, the group $X_{S_{37},\mathbb Q}(p)$ has $\cd_p=1$ and $H^2=0$, whereas $37\mid B_{32}$ gives $K_{62}(\mathbb Z)\{37\}\cong\mathbb Z/37\mathbb Z\neq0$).

\subsection{The standard parity condition \texorpdfstring{$(\mathbf P_q)$}{(P\_q)} and the Borel rank}\label{subsec:parity}

Recall Borel's rank theorem~\cite{Bor74}: for any number field $L$ with $r_1(L)$ real embeddings and $r_2(L)$ pairs of complex embeddings, and any integer $q\ge2$,
\[
\rk_{\mathbb Z} K_{2q-1}(\mathcal O_L)=
\begin{cases}
r_1(L)+r_2(L), & q\text{ odd},\\
r_2(L), & q\text{ even}.
\end{cases}
\]
Via Soul\'e's rational comparison $K_{2q-1}(\mathcal O_L)\otimes\mathbb Q_p\cong H^1_{\et}(\mathcal O_L[1/p],\mathbb Q_p(q))$~\cite{So79} (whose dimension is unaffected by enlarging $S\supseteq S_p(L)\cup S_\infty(L)$ since $q\ge2$), this computes $\dim_{\mathbb Q_p}H^1(X_{S,L},\mathbb Q_p(q))$. Equivariantly for $\Delta^\circ\cong\Gal(\sF/F^\circ)$ acting on $H^1(X_{S,\sF},\mathbb Q_p(q))$ (by Borel's theorem and the equivariant Euler characteristic formula), each real place $v$ of $F^\circ$ contributes $\idc{\psi_q^\circ(c_v)\ne(-1)^q}$ to the $\psi_q^\circ$-component, while each complex pair contributes $1$; hence the \emph{Borel rank} $r_q^\circ(F):=\dim_{\mathbb Q_p}H^1\big(X_{S,\sF},\mathbb Q_p(q)\big)^{\varepsilon_q}$ is given by
\[
r_q^\circ(F)=r_2(F^\circ)+\#\{v\text{ real in }F^\circ:\ \psi_q^\circ(c_v)\ne(-1)^q\}.
\]
We impose the \emph{standard parity condition}
\begin{equation}\label{eq:Pq}
(\mathbf P_q):\qquad r_q^\circ(F)=0.
\end{equation}
Concretely: in Case~\textup{(I)} ($F^\circ=F$) this is $F$ totally real and $q$ even (then $\psi_q^\circ=1$ and $\psi_q^\circ(c_v)=1=(-1)^q$); in Case~\textup{(II)} ($F^\circ=F^+$) it holds for both parities on the $(J=(-1)^q)$-eigenspace, since $\psi_q^\circ(c_v)=1=(-1)^q$ for $q$ even and $\psi_q^\circ(c_v)=\chi_{F/F^+}(c_v)=-1=(-1)^q$ for $q$ odd. (In Case~\textup{(I)} with $q$ odd, $\psi_q^\circ=1$ and $r_q^\circ(F)=r_1(F)>0$.) The rank identity of Lemma~\ref{lem:rank-eigenspace} shows that $(\mathbf P_q)$ is equivalent to $e_q^\circ X_{S_p,\sF_\infty}(p)^{\ab}$ being $\Lambda$-torsion.

\subsection{The \texorpdfstring{$\Lambda$}{Lambda}-rank of the \texorpdfstring{$p$}{p}-ramified module}\label{subsec:lambda-rank}

The following theorem of Iwasawa is the structural fact behind the Borel rank.

\begin{theorem}[Iwasawa; {\cite[Theorem (Iwasawa)]{Gre97}}, {\cite[Theorem~2.2]{Coates}}; see also \cite{Iwa73}]\label{thm:iwasawa-rank}
Let $K$ be a number field and $K_\infty/K$ its cyclotomic $\mathbb Z_p$-extension, $p$ odd. Then:
\begin{enumerate}[label=\textup{(\roman*)}]
\item $X_{S_p,K_\infty}(p)^{\ab}$ is a finitely generated $\Lambda$-module with no nonzero finite $\Lambda$-submodule;
\item $\rk_\Lambda X_{S_p,K_\infty}(p)^{\ab}=r_2(K)$;
\item the maximal everywhere unramified abelian pro-$p$ Iwasawa module $Y_\infty=\Gal(L_\infty/K_\infty)$ is $\Lambda$-torsion.
\end{enumerate}
For every finite $S\supseteq S_p\cup S_\infty$ one has $\rk_\Lambda X_{S,K_\infty}(p)^{\ab}=r_2(K)$ as well.
\end{theorem}

The $\Lambda$-rank of $X_S$ is unaffected by $S$ because every finite place is finitely decomposed in the cyclotomic tower: the localization sequence $0\to \mathrm{Loc}(K)\to X_{S,K_\infty}(p)^{\ab}\to X_{S_p,K_\infty}(p)^{\ab}\to0$ has $\Lambda$-torsion kernel $\mathrm{Loc}(K)$ (Lemma~\ref{lem:loc}).

\begin{lemma}[Rank of the character components]\label{lem:rank-eigenspace}
Let $\psi_q^\circ=\theta^q(\eta_q^\circ)^{-1}$ be as in \eqref{eq:psi}. Then
\[
\rk_\Lambda\big(e_q^\circ X_{S_p,\sF_\infty}(p)^{\ab}\big)=\dim_{\mathbb Q_p}H^1\big(X_{S_p,\sF},\mathbb Q_p(q)\big)^{\varepsilon_q}=r_q^\circ(F),
\]
where $r_q^\circ(F)$ is the Borel rank of \S\ref{subsec:parity}:
\begin{equation}\label{eq:rank-eigenspace}
r_q^\circ(F)=r_2(F^\circ)+\#\{v\text{ real in }F^\circ:\ \psi_q^\circ(c_v)\ne(-1)^q\}.
\end{equation}
In particular $(\mathbf P_q)\iff r_q^\circ(F)=0\iff e_q^\circ X_{S_p,\sF_\infty}(p)^{\ab}$ is $\Lambda$-torsion, and then $\lambda(e_q^\circ X_{S_p,\sF_\infty}(p)^{\ab})=\lambda\big(K_{2q-2}(F_\infty)^{\varepsilon_q}\big)$ is the classical Iwasawa $\lambda$-invariant of the torsion module.
\end{lemma}

\begin{proof}
Fix $n\ge0$ and put $\Gamma_n=\Gal(\sF_\infty/\sF_n)$. By Lemma~\ref{lem:3.3.1} the group $H^2(X_{S_p,\sF_n},\mathbb Z_p(q))$ is finite. The Bockstein sequence for $0\to\mathbb Z_p(q)\to\mathbb Q_p(q)\to D_p(q)\to0$ gives an exact sequence
\[
0\to H^1(X_{S_p,\sF_n},\mathbb Z_p(q))\otimes D_p\longrightarrow H^1(X_{S_p,\sF_n},D_p(q))\longrightarrow H^2(X_{S_p,\sF_n},\mathbb Z_p(q))\to0.
\]
After $\varepsilon_q$-projection (i.e.\ $e_{\psi_q^\circ}$-projection), Borel's theorem together with \S\ref{subsec:parity} shows that the corank of the middle term equals
\[
\rk_{\mathbb Z_p}H^1\big(X_{S_p,\sF_n},\mathbb Z_p(q)\big)^{\varepsilon_q} = r_q^\circ(F)p^n.
\]
On the other hand, Theorem~\ref{thm:bridge}\textup{(i)} identifies $H^1(X_{S_p,\sF_n},D_p(q))^{\varepsilon_q}$ with $\big((e_q^\circ X_{S_p,\sF_\infty}(p)^{\ab})(-q)_{\Gamma_n}\big)^*$, whose corank is $\rk_{\mathbb Z_p}\big((e_q^\circ X_{S_p,\sF_\infty}(p)^{\ab})(-q)_{\Gamma_n}\big)$.
For a finitely generated $\Lambda$-module $M$ one has $\rk_{\mathbb Z_p}(M_{\Gamma_n})=p^n\rk_\Lambda M+O(1)$ as $n\to\infty$ (by the structure theorem~\cite[Theorem~5.3.8]{NSW08} applied to $M/T_\Lambda(M)$ and $T_\Lambda(M)$). Applying this to $M=(e_q^\circ X_{S_p,\sF_\infty}(p)^{\ab})(-q)$ gives $p^n\rk_\Lambda(e_q^\circ X_{S_p,\sF_\infty}(p)^{\ab})+O(1)=r_q^\circ(F)p^n$. Letting $n\to\infty$ proves the claim.
\end{proof}

For a general $\mathbb Z_p$-extension $K_\infty/K$ the same argument gives
\begin{equation}\label{eq:general-rank}
\rk_\Lambda X_{S_p,K_\infty}(p)^{\ab}=r_2(K)+\lim_{n\to\infty}\frac{\delta_{K_n}}{p^n}\;\ge\;r_2(K),
\end{equation}
where $\delta_{K_n}$ is the Leopoldt defect of $K_n$ (Coates~\cite[Proposition~2.1]{Coates}); equality with $r_2(K)$ is the weak Leopoldt conjecture. Thus, beyond $r_2(K)$, positive $\Lambda$-rank can only arise from an unbounded Leopoldt defect (a typical trigger is a $p$-adic place splitting completely). In the cyclotomic case, $r_q^\circ(F)=r_2(F^\circ)+\#\{v\text{ real}:\psi_q^\circ(c_v)\ne(-1)^q\}$ is determined solely by the archimedean places.

\subsection{Structural invariants}\label{subsec:invariants}

For a finitely generated $\Lambda$-module $M$ we write $\rk_\Lambda(M)$ for its $\Lambda$-rank and $\lambda(M):=\lambda(T_\Lambda(M))$, $\mu(M):=\mu(T_\Lambda(M))$ for the Iwasawa invariants of its torsion submodule $T_\Lambda(M)$, even when $\rk_\Lambda(M)>0$; by the structure theorem $\lambda(M)=\rk_{\mathbb Z_p}(T_\Lambda(M))$, and $\mu(M)=0$ if and only if $T_\Lambda(M)$ is finitely generated over $\mathbb Z_p$. The condition $\mu(M)=0$ does not imply that $M$ is finitely generated over $\mathbb Z_p$.

For $K\in\{F,E\}$ we consider the finite-layer arithmetic groups\label{def:arithinv}
\[\begin{aligned}
K_{2q-2}(\mathcal O_{K_n})\{p\}^{\varepsilon_q} &:= H^2_{\et}\big(\mathcal O_{\sK_n}[1/p],\mathbb Z_p(q)\big)^{\varepsilon_q},\\
H^2\big(X_{S,K_n},\mathbb Z_p(q)\big)^{\varepsilon_q} &:= H^2_{\et}\big(\mathcal O_{\sK_n}[1/S],\mathbb Z_p(q)\big)^{\varepsilon_q},
\end{aligned}\]
and the \'etale wild kernel
\[
WK_{2q-2}^{\et}(K_n)^{\varepsilon_q}:=\ker\!\left(H^2_{\et}\big(\mathcal O_{\sK_n}[1/p],\mathbb Z_p(q)\big)\longrightarrow\bigoplus_{v\in S_p(\sK_n)}H^2\big(\sK_{n,v},\mathbb Z_p(q)\big)\right)^{\varepsilon_q}.
\]
Under corestriction we set
\[
\mathcal K_{2q-2}(K_\infty)^{\varepsilon_q}:=\varprojlim_{n,\cor}K_{2q-2}(\mathcal O_{K_n})\{p\}^{\varepsilon_q},\qquad
\mathcal{WK}_{2q-2}^{\et}(K_\infty)^{\varepsilon_q}:=\varprojlim_{n,\cor}WK_{2q-2}^{\et}(K_n)^{\varepsilon_q}.
\]
We denote their arithmetic Iwasawa invariants by
\[\begin{aligned}
&\lambda\big(K_{2q-2}(K_\infty)^{\varepsilon_q}\big), & &\mu\big(K_{2q-2}(K_\infty)^{\varepsilon_q}\big),\\
&\lambda\big(WK_{2q-2}^{\et}(K_\infty)^{\varepsilon_q}\big), & &\mu\big(WK_{2q-2}^{\et}(K_\infty)^{\varepsilon_q}\big),
\end{aligned}\]
respectively. Theorem~\ref{thm:bridge} identifies the first pair with the algebraic invariants of $e_q^\circ X_{S_p,\sK_\infty}(p)^{\ab}$, namely
\[\begin{aligned}
\lambda\big(K_{2q-2}(K_\infty)^{\varepsilon_q}\big) &= \lambda\big(e_q^\circ X_{S_p,\sK_\infty}(p)^{\ab}\big),\\
\mu\big(K_{2q-2}(K_\infty)^{\varepsilon_q}\big) &= \mu\big(e_q^\circ X_{S_p,\sK_\infty}(p)^{\ab}\big),
\end{aligned}\]
and similarly for the wild kernel (via \S\ref{subsec:PT}). Explicitly, by~\eqref{eq:paritymark},
\[
K_{2q-2}(\mathcal O_{K_n})\{p\}^{\varepsilon_q}=
\begin{cases}
K_{2q-2}(\mathcal O_{K_n})\{p\}, & \text{Case~\textup{(I)} ($q$ even)},\\[2pt]
K_{2q-2}(\mathcal O_{K_n})\{p\}^{J=(-1)^q}, & \text{Case~\textup{(II)}},
\end{cases}
\]
and likewise for $WK_{2q-2}^{\et}(K_n)^{\varepsilon_q}$ and $H^2(X_{S,K_n},\mathbb Z_p(q))^{\varepsilon_q}$ inside the $\Delta$-invariants (since $\psi_q^\circ|_\Delta=1$). \emph{All theorems in the CM case are stated for this projected component $(-)^{\varepsilon_q}$}, not for the full $K$-group.

\begin{remark}[On the two $K$-theories]\label{rem:ql}
For any number field $L$ and $q\ge2$, the Quillen--Lichtenbaum comparison together with Quillen localization at $p$ gives a canonical isomorphism
\begin{equation}\label{eq:ql}
K_{2q-2}(\mathcal O_L)\{p\}\xrightarrow{\ \sim\ }H^2_{\et}\big(\mathcal O_L[1/p],\mathbb Z_p(q)\big),
\end{equation}
and the right-hand side is $H^2(X_{S_p,L},\mathbb Z_p(q))$ when $\mu_p\subset L$, and $H^2(X_{S_p,L(\mu_p)},\mathbb Z_p(q))^{\Gal(L(\mu_p)/L)}$ in general. For $q\ge2$, $H^2(X_{S_p,L},\mathbb Q_p(q))=0$, and $H^2(X_{S,L},\mathbb Z_p(q))$ is finite for every finite $S\supseteq S_p\cup S_\infty$; consequently $H^2(X_{S,L},\mathbb Q_p(q))=H^2(X_{S,L},D_p(q))=0$.
\end{remark}

% ============================================================================
\section{Differential Modules and the Second Fundamental Sequence}\label{sec:diff}
% ============================================================================

We collect the single homological mechanism from~\cite[Chapter~V, \S6]{NSW08} that underlies both the cyclotomic homological bridge (\S\ref{sec:bridge}) and the relative free lifting theorem (\S\ref{sec:generator}).

Let $\mathsf C$ be a class of finite groups containing $\mathbb Z/p\mathbb Z$ and closed under taking subgroups, homomorphic images and extensions (in our applications, the class of finite $p$-groups), and let $\mathcal G$ be a pro-$\mathsf C$-group. Write $\mathcal C(\mathbb Z_p[[\mathcal G]])$ and $\mathcal D(\mathbb Z_p[[\mathcal G]])$ for the abelian categories of compact and discrete left $\mathbb Z_p[[\mathcal G]]$-modules, respectively; they are contravariantly equivalent via Pontryagin duality $M\mapsto M^*=\Hom_{\mathrm{cont}}(M,D_p)$~\cite[\S5.2]{NSW08}. Let $\alpha:\mathbb Z_p[[\mathcal G]]\to\mathbb Z_p$ be the augmentation and $I_{\mathcal G}:=\ker(\alpha)$ the augmentation ideal.

By~\cite[Definition~5.6.1]{NSW08}, a \emph{derivation} of $\mathbb Z_p[[\mathcal G]]$ into a compact $\mathbb Z_p[[\mathcal G]]$-module $A$ is a continuous $\mathbb Z_p$-linear map $D:\mathbb Z_p[[\mathcal G]]\to A$ satisfying the twisted Leibniz rule $D(fg)=D(f)\alpha(g)+f\cdot D(g)$; restricting to $\mathcal G$ gives a continuous $1$-cocycle. The module of (noncommutative) differential forms $\Omega_{\mathbb Z_p[[\mathcal G]]}$~\cite[Definition~5.6.2]{NSW08} carries the universal derivation $d$, and by~\cite[Proposition~5.6.3]{NSW08}
\[
\Hom_{\mathrm{cont},\mathbb Z_p[[\mathcal G]]}\big(\Omega_{\mathbb Z_p[[\mathcal G]]},A\big)\xrightarrow{\ \sim\ }\operatorname{Der}(\mathcal G,A),\qquad
\Omega_{\mathbb Z_p[[\mathcal G]]}\xrightarrow{\ \sim\ }I_{\mathcal G},\quad dg\longmapsto g-1.
\]
If $\mathcal F$ is a free pro-$\mathsf C$-group of finite rank $r$ on $x_1,\dots,x_r$, then $\Omega_{\mathbb Z_p[[\mathcal F]]}$ is free of rank $r$ over $\mathbb Z_p[[\mathcal F]]$ on $dx_1,\dots,dx_r$~\cite[Proposition~5.6.4]{NSW08}; more generally, if $1\to H\to\mathcal G\to\mathbb Z_p\to1$ with $p\nmid|H|$ (e.g.\ $\mathcal G=\mathbb Z_p$ or $\Delta\times\Gamma$), then $I_{\mathcal G}$ is free of rank one over $\mathbb Z_p[[\mathcal G]]$~\cite[Proposition~5.6.12]{NSW08}.

\begin{proposition}[Relative differential module and second fundamental sequence]\label{prop:diff-sfs}
Let $1\to\mathcal N\to\mathcal G\to Q\to1$ be an exact sequence of pro-$\mathsf C$-groups, and define the \emph{relative differential module}
\begin{equation}\label{eq:prop31-def}
\Omega_{\mathcal G/Q}:=\mathbb Z_p[[Q]]\widehat\otimes_{\mathbb Z_p[[\mathcal G]]}\Omega_{\mathbb Z_p[[\mathcal G]]}\;\cong\;I_{\mathcal G}/\overline{I_{\mathcal N}I_{\mathcal G}}\;\in\;\mathcal C\big(\mathbb Z_p[[Q]]\big).
\end{equation}
Then:
\begin{enumerate}[label=\textup{(\roman*)}]
\item \textbf{Second fundamental sequence.} There is a canonical short exact sequence of compact left $\mathbb Z_p[[Q]]$-modules
\begin{equation}\label{eq:prop31-sfs}
0\longrightarrow \mathcal N^{\ab}(p)\xrightarrow{\ \iota_{\mathcal N}\ }\Omega_{\mathcal G/Q}\longrightarrow I_Q\longrightarrow0,
\end{equation}
where $\mathcal N^{\ab}(p)$ is the maximal abelian pro-$p$ quotient of $\mathcal N$ and $\iota_{\mathcal N}(n\bmod\overline{[\mathcal N,\mathcal N]\mathcal N^{p'}})=1\otimes dn\leftrightarrow(n-1)\bmod \overline{I_{\mathcal N}I_{\mathcal G}}$; it carries the conjugation $Q$-action.
\item \textbf{Coinvariants.} Taking $Q$-coinvariants gives $(\Omega_{\mathcal G/Q})_Q\cong I_{\mathcal G}/I_{\mathcal G}^2\cong\mathcal G^{\ab}(p)$.
\item \textbf{Derivation dictionary.} Let $A$ be a compact or discrete $\mathbb Z_p[[Q]]$-module, regarded as a $\mathbb Z_p[[\mathcal G]]$-module via $\mathcal G\twoheadrightarrow Q$. There is a canonical isomorphism
\begin{equation}\label{eq:prop31-der}
\Hom_{\mathrm{cont},\mathbb Z_p[[Q]]}\big(\Omega_{\mathcal G/Q},A\big)\xrightarrow{\ \sim\ }\operatorname{Der}(\mathcal G,A)=Z^1_{\mathrm{cont}}(\mathcal G,A),
\end{equation}
sending $\phi$ to $g\mapsto\phi(1\otimes dg)=\phi(g-1\bmod \overline{I_{\mathcal N}I_{\mathcal G}})$. Under~\eqref{eq:prop31-sfs}, $\Hom(I_Q,A)\cong Z^1(Q,A)$, and $A\to\Hom_{\mathrm{cont}}(I_Q,A)$ induced by $I_Q\hookrightarrow\mathbb Z_p[[Q]]$ sends $a$ to the principal derivation $g\mapsto(g-1)a$ in $B^1(Q,A)=B^1(\mathcal G,A)$.
\end{enumerate}
\end{proposition}

\begin{proof}
This is standard profinite group cohomology: see~\cite[Propositions~5.6.3, 5.6.5 and the remark on p.~321]{NSW08} for (i)--(ii) and the compact derivation dictionary; for discrete $A$ in (iii) pass to finite quotients $A'\subseteq A$. The closedness of $\overline{I_{\mathcal N}I_{\mathcal G}}$ reflects that $\mathbb Z_p[[Q]]=\mathbb Z_p[[\mathcal G]]/I_{\mathcal N}^{\mathrm{cl}}$ with the closed ideal generated by $I_{\mathcal N}$.
\end{proof}

We also record the elementary idempotent projection formulas used repeatedly across $\Delta^\circ\times G$. Since $\gcd(|G|,|\Delta^\circ|)=1$, one has $\mathbb Z_p[\Delta^\circ\times G]\cong\mathbb Z_p[\Delta^\circ]\otimes_{\mathbb Z_p}\mathbb Z_p[G]$, hence
\[
e_q^\circ\mathbb Z_p[\Delta^\circ\times G]\cong\mathbb Z_p[G],\qquad
e_q^\circ\mathbb Z_p[G]=\delta_q(F)\,\mathbb Z_p[G]
\]
on any $\Delta^\circ$-trivial module (such as $I_G$, $\mathbb Z_p$, $H_2(G,\mathbb Z_p)$, or $G^{\ab}$); the second identity means that $e_q^\circ$ acts by the scalar $\delta_q(F)\in\{0,1\}$ on modules with trivial $\Delta^\circ$-action. Under Pontryagin duality $e_q^\circ$ dualizes to $e_{-q}^\circ$.

\begin{remark}[Why a relative differential module]
For a free pro-$p$ group $\mathcal F$ the module $\Omega_{\mathbb Z_p[[\mathcal F]]}$ is free of the correct rank; for a general pro-$p$ group $\mathcal G$ the relative module $\Omega_{\mathcal G/Q}$ replaces it by an object that is still controlled from $Q$ and whose second fundamental sequence quantifies the difference between $\mathcal G$ and $Q$ through the abelianization $\mathcal N^{\ab}(p)$. This is the source of both the cyclotomic bridge (take $\mathcal G=X_{S,\sF}(p)$, $Q=\Gamma$) and the free lifting theorem of \S\ref{sec:generator} (take $\mathcal G=X_{S,\sF_\infty}(p)$, $Q=G$).
\end{remark}

% ============================================================================
\section{The Cyclotomic Layer: Kummer Descent, Homological Bridge, and the Inertia Sequence}\label{sec:bridge}
% ============================================================================

\subsection{Quillen localization and vanishing in degree two}

\begin{lemma}[Quillen localization in higher degrees]\label{lem:3.3.1}
For any number field $K$, odd prime $p$ and integer $q\ge2$, Quillen localization yields canonical isomorphisms
\begin{equation}\label{eq:lem331}
K_{2q-2}(\mathcal O_K)\{p\}\xrightarrow{\ \sim\ }K_{2q-2}(\mathcal O_K[1/p])\{p\}\xrightarrow{\ \sim\ }H^2_{\et}\big(\mathcal O_K[1/p],\mathbb Z_p(q)\big).
\end{equation}
For any finite $S\supseteq S_p(K)\cup S_\infty(K)$ the group $H^2(X_{S,K},\mathbb Z_p(q))$ is finite, and
\begin{equation}\label{eq:h2zero}
H^2(X_{S,K},\mathbb Q_p(q))=H^2(X_{S,K},D_p(q))=0.
\end{equation}
\end{lemma}

\begin{proof}
By Quillen~\cite{Qui72} (see also~\cite[Chapter~IV, Corollary~1.13; Chapter~V, (6.6) and Theorem~6.8]{Weibel}), for $v\in S_p(K)$ the residue field $\kappa(v)$ has $p\nmid|\kappa(v)|^{q-1}-1$ and $K_{2q-2}(\kappa(v))=0$, $K_{2q-3}(\kappa(v))\{p\}=0$; Quillen localization therefore adds no $p$-primary summand. The remaining isomorphisms are Soul\'e~\cite{So79}, Dwyer--Friedlander~\cite{DF85}, Voevodsky~\cite[Theorem~6.16]{Voe11} (using Rost's norm varieties~\cite[Theorems~0.1 and~0.3]{HW09}), and Ji--Qin~\cite{JQ13}; for the cohomological comparison see~\cite[Ch.~VI, Theorem~8.2]{Weibel}. For larger $S$, localization and $\cd_pX_{S,K}\le2$~\cite[Proposition~8.3.18]{NSW08} give finiteness of $H^2(X_{S,K},\mathbb Z_p(q))$; then $H^2(X_{S,K},\mathbb Q_p(q))=0$ and, from $0\to\mathbb Z_p(q)\to\mathbb Q_p(q)\to D_p(q)\to0$ and $H^3(X_{S,K},\mathbb Z_p(q))=0$, also $H^2(X_{S,K},D_p(q))=0$.
\end{proof}

\begin{lemma}[Degree-two vanishing at the infinite level and for the pro-$p$ quotient]\label{lem:h2infty}
Let $S\supseteq S_p\cup S_\infty$ be finite. Then
\[
H^2\big(X_{S,\sF_\infty},D_p(q)\big)=0,\qquad
H^2\big(X_{S,\sF_\infty}(p),D_p(q)\big)=0,\qquad
H^2\big(X_{S,\sE_\infty}(p),D_p(q)\big)=0.
\]
\end{lemma}

\begin{proof}
By Lemma~\ref{lem:3.3.1}, $H^2(X_{S,\sF_n},D_p(q))=0$ for every $n$. Let $\Gamma_n=\Gal(\sF_\infty/\sF_n)$. Since $\cd_p\Gamma_n=1$~\cite[Corollary~3.5.16]{NSW08}, one has $H^i(\Gamma_n,-)=0$ for all $i\ge2$ and all $p$-primary discrete $\Gamma_n$-modules. The Hochschild--Serre exact sequence~\cite[Proposition~1.6.7 and Corollary~2.4.2]{NSW08} for $\sF_\infty/\sF_n$ therefore yields
\[
H^2\big(X_{S,\sF_n},D_p(q)\big) \longrightarrow H^2\big(X_{S,\sF_\infty},D_p(q)\big)^{\Gamma_n} \longrightarrow H^2\big(\Gamma_n,H^1(X_{S,\sF_\infty},D_p(q))\big) = 0,
\]
so $H^2(X_{S,\sF_\infty},D_p(q))^{\Gamma_n}=0$ for every $n$. Every element of this discrete $\Gamma$-module is fixed by some open subgroup $\Gamma_n$; hence the module vanishes.

Now let $N=\ker\big(X_{S,\sF_\infty}\twoheadrightarrow X_{S,\sF_\infty}(p)\big)$. Every continuous homomorphism $N\to D_p$ has pro-$p$ image; but $N$ has no nontrivial pro-$p$ quotient (otherwise the corresponding quotient of $X_{S,\sF_\infty}$ would be a strictly larger pro-$p$ quotient). Hence $H^1(N,D_p)=\Hom_{\mathrm{cont}}(N,D_p)=0$, and the inflation--restriction exact sequence~\cite[Proposition~1.6.7]{NSW08} yields an injection
\[
H^2\big(X_{S,\sF_\infty}(p),D_p(q)\big)\hookrightarrow H^2\big(X_{S,\sF_\infty},D_p(q)\big)=0.
\]
The same argument applies to $\sE_\infty$.
\end{proof}

\subsection{The finite-layer homological bridge}

\begin{theorem}[Character pairing, finite-layer bridge, and growth]\label{thm:bridge}
Let $K\in\{F,E\}$.
\begin{enumerate}[label=\textup{(\roman*)}]
\item \textbf{Character pairing and Bockstein bridge (unconditional).} For every $n\ge0$ there is a natural isomorphism
\begin{equation}\label{eq:pair}
\big(H^1(X_{S_p,\sK_n},D_p(q))^{\varepsilon_q}\big)^*\simeq\big((e_q^\circ X_{S_p,\sK_\infty}(p)^{\ab})(-q)\big)_{\Gamma_n},
\end{equation}
and dualizing the Bockstein sequence for $0\to\mathbb Z_p(q)\to\mathbb Q_p(q)\to D_p(q)\to0$ gives
\begin{equation}\label{eq:bridge}
\big(K_{2q-2}(\mathcal O_{K_n})\{p\}^{\varepsilon_q}\big)^{*}\cong T_{\mathbb Z_p}\big((e_q^\circ X_{S_p,\sK_\infty}(p)^{\ab})(-q)_{\Gamma_n}\big),
\end{equation}
and, with $S$ in place of $S_p$,
\[
\big(H^2(X_{S,K_n},\mathbb Z_p(q))^{\varepsilon_q}\big)^{*}\cong T_{\mathbb Z_p}\big((e_q^\circ X_{S,\sK_\infty}(p)^{\ab})(-q)_{\Gamma_n}\big).
\]
\item \textbf{Rank-zero bridge and Iwasawa growth.} Suppose $e_q^\circ X_{S_p,\sK_\infty}(p)^{\ab}$ is $\Lambda$-torsion \textup{(}which holds under $(\mathbf P_q)$ by Lemma~\ref{lem:rank-eigenspace}\textup{)}. Then $(e_q^\circ X_{S_p,\sK_\infty}(p)^{\ab})(-q)_{\Gamma_n}$ is finite for every $n\ge0$, so~\eqref{eq:bridge} simplifies to
\[
\big(K_{2q-2}(\mathcal O_{K_n})\{p\}^{\varepsilon_q}\big)^*\cong (e_q^\circ X_{S_p,\sK_\infty}(p)^{\ab})(-q)_{\Gamma_n},
\]
and one has
\begin{equation}\label{eq:arithinv}
\lambda\big(K_{2q-2}(K_\infty)^{\varepsilon_q}\big)=\lambda\big(e_q^\circ X_{S_p,\sK_\infty}(p)^{\ab}\big),\qquad \mu\big(K_{2q-2}(K_\infty)^{\varepsilon_q}\big)=\mu\big(e_q^\circ X_{S_p,\sK_\infty}(p)^{\ab}\big),
\end{equation}
that is,
\[
v_p\big|K_{2q-2}(\mathcal O_{K_n})\{p\}^{\varepsilon_q}\big|
=\mu\big(K_{2q-2}(K_\infty)^{\varepsilon_q}\big)p^n+\lambda\big(K_{2q-2}(K_\infty)^{\varepsilon_q}\big)n+O(1),
\]
and similarly for $S$ and for the wild kernels $WK_{2q-2}^{\et}(K_n)^{\varepsilon_q}$.
\end{enumerate}
\end{theorem}

\begin{proof}
\emph{Part~\textup{(i)}.} On $\sK_\infty$ all $p$-power roots of unity lie, so $X_{S_p,\sK_\infty}$ acts trivially on $D_p(q)$, while the auxiliary group $\Delta^\circ$ acts on the coefficients by $\theta^q$. By the Hochschild--Serre exact sequence~\cite[Proposition~1.6.7]{NSW08} for $\sK_\infty/\sK_n$ (using $H^1(\Gamma_n,D_p(q))=0$ for $q\ge2$ since $D_p(q)$ is divisible and $\chi_{\mathrm{cyc}}(\gamma_0^{p^n})^q\ne1$), $H^1(X_{S_p,\sK_n},D_p(q))\cong H^1(X_{S_p,\sK_\infty},D_p(q))^{\Gamma_n}=\Hom_{\mathrm{cont}}(M,D_p(q))^{\Gamma_n}$, where $M:=X_{S_p,\sK_\infty}(p)^{\ab}$. For $f\in\Hom_{\mathrm{cont}}(M,D_p(q))$ and $\sigma\in\Delta^\circ$, one has $(\sigma f)(x)=\theta^q(\sigma)\,f(\sigma^{-1}x)$; hence
\[
e_{\psi_q^\circ}\Hom(M,D_p(q))=\Hom(e_{\theta^q(\psi_q^\circ)^{-1}}M,D_p)=\Hom(e_q^\circ M,D_p).
\]
Since $D_p$ is injective, taking $\Gamma_n$-invariants of $\Hom$ equals $\Hom$ of the coinvariants~\cite[Theorem~1.1.11 and~\S 5.2]{NSW08}; together with the twist $(-q)$ this gives~\eqref{eq:pair}. Next, the coefficient sequence $0\to\mathbb Z_p(q)\to\mathbb Q_p(q)\to D_p(q)\to0$ and~\eqref{eq:h2zero} give, after $\varepsilon_q$-projection,
\begin{equation}\label{eq:bockstein}
\begin{aligned}
0 &\longrightarrow H^1\big(X_{S_p,\sK_n},\mathbb Z_p(q)\big)^{\varepsilon_q}\otimes_{\mathbb Z_p}D_p \\
  &\longrightarrow H^1\big(X_{S_p,\sK_n},D_p(q)\big)^{\varepsilon_q}
   \longrightarrow K_{2q-2}(\mathcal O_{K_n})\{p\}^{\varepsilon_q}\longrightarrow 0.
\end{aligned}
\end{equation}
The left term is divisible (dual to a $\mathbb Z_p$-free module) and the right term is finite, so dualizing via~\eqref{eq:pair} selects $T_{\mathbb Z_p}$ of the middle dual and gives~\eqref{eq:bridge} (and likewise with $S$ in place of $S_p$).

\emph{Part~\textup{(ii)}.} When $L:=(e_q^\circ X_{S_p,\sK_\infty}(p)^{\ab})(-q)$ is $\Lambda$-torsion, $H^1(X_{S_p,\sK_n},\mathbb Z_p(q))^{\varepsilon_q}$ has $\mathbb Z_p$-rank zero (by Lemma~\ref{lem:rank-eigenspace}), so the left term of~\eqref{eq:bockstein} vanishes and $H^1(X_{S_p,\sK_n},D_p(q))^{\varepsilon_q}\xrightarrow{\sim} K_{2q-2}(\mathcal O_{K_n})\{p\}^{\varepsilon_q}$. Dualizing via~\eqref{eq:pair} yields $\big(K_{2q-2}(\mathcal O_{K_n})\{p\}^{\varepsilon_q}\big)^*\cong L_{\Gamma_n}$; finiteness of the arithmetic group forces $L_{\Gamma_n}$ to be finite for every $n\ge0$. Since $L$ is a finitely generated torsion $\Lambda$-module with no nonzero finite $\Lambda$-submodule (Theorem~\ref{thm:iwasawa-rank}), the standard Iwasawa growth formula~\cite[Proposition~5.3.17]{NSW08} (see also~\cite{Iwa73}) gives $v_p|L_{\Gamma_n}|=\mu(L)p^n+\lambda(L)n+O(1)$, proving~\eqref{eq:arithinv}. The wild kernel is treated in \S\ref{subsec:PT} by the Poitou--Tate sequence.
\end{proof}

\subsection{The adjoint and compatibility with corestriction}\label{subsec:adjoint}

For a finitely generated torsion $\Lambda$-module $T$, its \emph{Iwasawa adjoint} is $\alpha(T):=\Ext^1_\Lambda(T,\Lambda)^\iota$. When $T$ has no nonzero finite $\Lambda$-submodule and finite coinvariants $T_{\Gamma_n}$ for all $n$, standard adjoint theory~\cite[Definition~5.5.5 and Proposition~5.5.6]{NSW08} (see also~\cite{Iwa73}) provides natural isomorphisms $\alpha(T)_{\Gamma_n}\simeq (T_{\Gamma_n})^*$ and $\alpha(T)\simeq\varprojlim_n (T_{\Gamma_n})^*$ (where the transition on the right is dual to the norm map $T_{\Gamma_n}\to T_{\Gamma_{n+1}}$), equivariant for any commuting finite-group action.

\begin{corollary}\label{cor:adjoint}
Assume $\rk_\Lambda(e_q^\circ X_{S_p,\sK_\infty}(p)^{\ab})=0$ \textup{(}i.e.\ $(\mathbf P_q)$\textup{)}, put $T:=(e_q^\circ X_{S_p,\sK_\infty}(p)^{\ab})(-q)$, and set $\mathcal K_{2q-2}(K_\infty)^{\varepsilon_q}:=\varprojlim_{n,\cor}K_{2q-2}(\mathcal O_{K_n})\{p\}^{\varepsilon_q}$. Then there is a natural $\mathbb Z_p[G]$-isomorphism
\begin{equation}\label{eq:Kadjoint}
\mathcal K_{2q-2}(K_\infty)^{\varepsilon_q}\xrightarrow{\ \sim\ } \alpha(T),
\end{equation}
even if $\mu\big(K_{2q-2}(K_\infty)^{\varepsilon_q}\big)\ne0$. When $\mu\big(K_{2q-2}(K_\infty)^{\varepsilon_q}\big)=0$ it induces a $G$-equivariant rational identification $\mathcal K_{2q-2}(K_\infty)^{\varepsilon_q}\otimes_{\mathbb Z_p}\mathbb Q_p\simeq\big((e_q^\circ X_{S_p,\sK_\infty}(p)^{\ab})\otimes_{\mathbb Z_p}\mathbb Q_p\big)^\vee$.
\end{corollary}

\begin{proof}
By Theorem~\ref{thm:bridge}\textup{(ii)}, $\big(K_{2q-2}(\mathcal O_{K_n})\{p\}^{\varepsilon_q}\big)^*\cong T_{\Gamma_n}$ is finite for every $n$. Dualizing gives $K_{2q-2}(\mathcal O_{K_n})\{p\}^{\varepsilon_q}\simeq (T_{\Gamma_n})^*$ compatibly with corestriction (corresponding to the norm $T_{\Gamma_n}\to T_{\Gamma_{n+1}}$), so passing to the inverse limit via the standard adjoint isomorphism $\alpha(T)\simeq\varprojlim_n(T_{\Gamma_n})^*$~\cite[Proposition~5.5.6]{NSW08} yields~\eqref{eq:Kadjoint}. If $\mu=0$, then $e_q^\circ X_{S_p,\sK_\infty}(p)^{\ab}$ is a finite free $\mathbb Z_p$-lattice: for such a lattice $T$ with dual lattice $T^d=\Hom_{\mathbb Z_p}(T,\mathbb Z_p)$ one has
\begin{equation}\label{eq:dualattice}
(T_{\Gamma_n})^*\simeq\omega_n^{-1}T^d/T^d\xrightarrow{\ \omega_n\ }T^d/\omega_n T^d,
\end{equation}
and the norm transitions correspond to the natural quotient maps. Hence the inverse limit is $T^d$ with contragredient action. This gives the rational statement and the integral dual-lattice identification in rank zero.
\end{proof}

\Needspace{10\baselineskip}
\subsection{The integral inertia sequence}\label{subsec:inertia}

\begin{lemma}[Integral inertia sequence]\label{lem:loc}
Let $K\in\{F,E\}$ (with $K^\circ=F^\circ$ or $E^\circ$). There is an exact sequence of compact $\Lambda$-modules, equivariant for the auxiliary and comparison groups before projection,
\begin{equation}\label{eq:inertia}
\begin{gathered}
0\longrightarrow e_q^\circ \mathrm{Loc}(K)\longrightarrow e_q^\circ X_{S,\sK_\infty}(p)^{\ab}\longrightarrow e_q^\circ X_{S_p,\sK_\infty}(p)^{\ab}\longrightarrow0,\\
\mathrm{Loc}(K):=\bigoplus_{\substack{u\in S_{\mathrm{fin}}(\sK_\infty)\setminus S_p(\sK_\infty)}}\mathbb Z_p(1).
\end{gathered}
\end{equation}
The summands are permuted by the Galois groups, with the cyclotomic character on stabilizers. In particular $e_q^\circ \mathrm{Loc}(K)$ is finite free over $\mathbb Z_p$ and $\Lambda$-torsion. Both $e_q^\circ X_{S,\sK_\infty}(p)^{\ab}$ and $e_q^\circ X_{S_p,\sK_\infty}(p)^{\ab}$ have no nonzero finite $\Lambda$-submodule, and
\begin{equation}\label{eq:locinv}
\mu\big(e_q^\circ X_{S,\sK_\infty}(p)^{\ab}\big)=\mu\big(e_q^\circ X_{S_p,\sK_\infty}(p)^{\ab}\big),\qquad
\lambda\big(e_q^\circ X_{S,\sK_\infty}(p)^{\ab}\big)=\lambda\big(e_q^\circ X_{S_p,\sK_\infty}(p)^{\ab}\big)+s_q^\circ(K).
\end{equation}
\end{lemma}

\begin{proof}
At $\sF_\infty$, localization with purity~\cite{So79,Sch79} with coefficients $D_p$ and $H^2(X_{S_p,\sF_\infty},D_p)=0$ (from Lemma~\ref{lem:h2infty} with $S=S_p$, using $D_p\cong D_p(q)$ as $X_{S_p,\sF_\infty}$-modules since $\mu_{p^\infty}\subset\sF_\infty$) gives
\[
0\to H^1(X_{S_p},D_p)\to H^1(X_S,D_p)\to\bigoplus_{u\nmid p}H^0(\kappa(u),D_p(-1))\to0;
\]
this is the direct limit of the finite-layer localization sequences with the restriction maps, using purity. The residue field $\kappa(u)$ contains the reductions of all $p$-power roots of unity since $u\nmid p$. Dualizing via Pontryagin duality~\cite[Theorem~1.1.11]{NSW08} yields the integral sequence. The number of summands is finite by finite decomposition; induction from the auxiliary stabilizer gives a rank-one $e_q^\circ$-summand per base prime exactly when $\delta_{1-q,v}^\circ=1$, whence $\rk_{\mathbb Z_p}(e_q^\circ \mathrm{Loc}(K))=s_q^\circ(K)$, and, more precisely,
\[
e_q^\circ \mathrm{Loc}(E)=\bigoplus_{\substack{v\in S_{\mathrm{fin}}(F_\infty^\circ)\setminus S_p(F_\infty^\circ)\\ \delta_{1-q,v}^\circ=1}}\Ind_{T_{w/v}}^G\mathbb Z_p(1)\quad\text{as a }\mathbb Z_p[G]\text{-module}
\]
(up to the permutation of the $G$-orbits of places above $v$, encoded by the induction). The absence of finite $\Lambda$-submodules of $e_q^\circ X_{S,\sK_\infty}(p)^{\ab}$ follows from that of $e_q^\circ X_{S_p,\sK_\infty}(p)^{\ab}$: any finite submodule of $e_q^\circ X_{S,\sK_\infty}(p)^{\ab}$ maps to zero in $e_q^\circ X_{S_p,\sK_\infty}(p)^{\ab}$ and would lie in the $\mathbb Z_p$-free $e_q^\circ \mathrm{Loc}(K)$. Finite generation follows as well. Finally, for a short exact sequence with $\Lambda$-torsion kernel $I$, the preimage of the torsion of the quotient is exactly the torsion of the middle term; applying this to~\eqref{eq:inertia} and using additivity of the torsion invariants ($e_q^\circ \mathrm{Loc}(K)$ has $\mu=0$) gives~\eqref{eq:locinv}.
\end{proof}

\begin{remark}[The two count identities]\label{rem:count}
Counting the $G$-modules $e_q^\circ \mathrm{Loc}(E)$ and $e_q^\circ \mathrm{Loc}(F)$ gives the two identities
\begin{align}
|G|\,s_q^\circ(F)-s_q^\circ(E)&=\sum_{w\nmid p}\delta_{1-q,v}^\circ\big(e(w/v)-1\big),\label{eq:tamecount}\\
|G|\,c_p^\circ(F)-c_p^\circ(E)&=\sum_{w\mid p}\delta_{1-q,v}^\circ\big(d(w/v)-1\big),\label{eq:wildcount}
\end{align}
where $d(w/v):=[E_{\infty,w}^\circ:F_{\infty,v}^\circ]=|G_w|$ is the local degree in the tower and the sums run over the places $w$ of $E_\infty^\circ$ above $v$ of $F_\infty^\circ$. In the first sum it suffices to take the places above $S$; all others are unramified. These identities will be used at the end of \S\ref{sec:bigdiag} to pass from the Chevalley--Weil formula to the numerical Kida formulas.
\end{remark}

% ============================================================================
\section{The Relative Layer: Compatible Actions, Compact Projectivity, and Freeness of \texorpdfstring{$e_q^\circ\Omega_G$}{e\_q\^o Omega\_G}}\label{sec:generator}
% ============================================================================

Since $X_{S,\sE_\infty}(p)\trianglelefteq X_{S,\sF_\infty}(p)$ and $X_{S,\sF_\infty}(p)/X_{S,\sE_\infty}(p)\cong\Gal(\sE_\infty/\sF_\infty)=G$, the exact sequence $1\to X_{S,\sE_\infty}(p)\to X_{S,\sF_\infty}(p)\to G\to1$ has finite quotient $G$; both $X_{S,\sF_\infty}(p)$ and $X_{S,\sE_\infty}(p)$ are pro-$p$ groups. Put $\Lambda_{X_{S,\sF_\infty}(p)}:=\mathbb Z_p[[X_{S,\sF_\infty}(p)]]$, $R:=\mathbb Z_p[G]$, and let
\[
\Omega_G:=\Omega_{X_{S,\sF_\infty}(p)/G}=R\widehat\otimes_{\Lambda_{X_{S,\sF_\infty}(p)}} I_{X_{S,\sF_\infty}(p)}\simeq I_{X_{S,\sF_\infty}(p)}/\overline{I_{X_{S,\sE_\infty}(p)}I_{X_{S,\sF_\infty}(p)}}.
\]
Then the second fundamental sequence~\eqref{eq:prop31-sfs} reads
\begin{equation}\label{eq:sfs}
0\longrightarrow X_{S,\sE_\infty}(p)^{\ab}\longrightarrow\Omega_G\longrightarrow I_G\longrightarrow0,
\qquad (\Omega_G)_G\simeq X_{S,\sF_\infty}(p)^{\ab}.
\end{equation}
Since $\sF_S(p)/F^\circ$ is Galois with group $\mathcal P$ sitting in $1\to X_{S,\sE_\infty}(p)\to\mathcal P\to\Delta^\circ\times G\times\Gamma\to1$, choosing a profinite Schur--Zassenhaus complement~\cite[2.3.15]{RZ10} $\widetilde{\Delta^\circ}$ to $X_{S,\sE_\infty}(p)$ over $\Delta^\circ$ and a continuous section $\widetilde\Gamma$ to $\Gamma\cong\mathbb Z_p$ inside $N_{\mathcal P}(\widetilde{\Delta^\circ})$ yields commuting conjugation actions of $\Delta^\circ$ and $\Gamma$ on $\Omega_G$ that commute with the left $R$-action and induce the intrinsic actions on $X_{S,\sF_\infty}(p)^{\ab}$ and $X_{S,\sE_\infty}(p)^{\ab}$ (and trivial action on $I_G$; all arithmetic invariants below are independent of this choice). Setting $P:=e_q^\circ\Omega_G$, the $e_q^\circ$-projection of~\eqref{eq:sfs} is an exact sequence of compact $\Lambda[G]$-modules
\begin{equation}\label{eq:sfsproj}
0\longrightarrow e_q^\circ X_{S,\sE_\infty}(p)^{\ab}\longrightarrow P\longrightarrow\delta_q(F)\,I_G\longrightarrow0,
\qquad P_G\simeq e_q^\circ X_{S,\sF_\infty}(p)^{\ab},\qquad P:=e_q^\circ\Omega_G.
\end{equation}

\begin{lemma}[{Abstract compact $\Lambda[G]$-module criterion}]\label{lem:proj}
Let $G$ be a finite $p$-group, $R:=\mathbb Z_p[G]$, and let $P$ be a compact left $\Lambda[G]$-module such that:
\begin{enumerate}[label=\textup{(\alph*)}]
\item $\Ext^1_R(P,\mathbb F_p)=0$ in the category of compact $R$-modules, and
\item the coinvariant module $P_G$ is finitely generated over $\Lambda$.
\end{enumerate}
Then $P$ is projective in the category of compact $R$-modules and finitely generated over $\Lambda[G]$; in particular, $P$ is $p$-torsion-free, $\widehat H^*(G,P)=0$, and $\mu(T_\Lambda(P))=0$. If moreover $P_G$ is finite free over $\mathbb Z_p$ of rank $m$, then $P\simeq R^{\,m}$.
\end{lemma}

\begin{proof}
By Pontryagin duality~\cite[Corollary~5.2.9]{NSW08}, condition~\textup{(a)} gives $\Ext^1_R(\mathbb F_p,P^*)=0$ in the discrete $p$-primary category. Since $G$ is a finite $p$-group, $\mathbb F_p$ is its unique simple discrete $R$-module, so induction on length gives $\Ext^1_R(L,P^*)=0$ for every finite $L$. As every finitely generated discrete $p$-primary $R$-module is finite, Zorn's lemma shows that any map from a submodule into $P^*$ extends to the whole module; thus $P^*$ is injective and $P$ is compact projective over $R$. Being a direct summand of a topologically free compact $R$-module, $P$ is $p$-torsion-free and has $\widehat H^*(G,P)=0$ (dually, $P^*$ is a summand of a coinduced module with divisible $p$-primary coefficients).

By~\textup{(b)}, $P/\mathfrak m P\cong P_G/(p,T)P_G$ is finite-dimensional over $\mathbb F_p$, where $\mathfrak m=(p,T)+I_G$ is the maximal ideal of the local Noetherian ring $\Lambda[G]$. Topological Nakayama~\cite[Lemma~5.2.18]{NSW08} yields a surjection $\Lambda[G]^k\twoheadrightarrow P$ (with finitely generated kernel), and since $P$ is $p$-torsion-free, $\mu(T_\Lambda(P))=0$. Finally, if $P_G\simeq\mathbb Z_p^m$, compact Nakayama over the local ring $R$~\cite[Lemma~5.2.18 and Corollary~5.2.20]{NSW08} implies that $P$ is finitely generated projective of rank $m$, hence free: $P\simeq R^{\,m}$.
\end{proof}

\begin{theorem}[Freeness of $e_q^\circ\Omega_G$ in rank zero]\label{thm:free}
Assume $(\mathbf P_q)$ \textup{(}i.e.\ $\rk_\Lambda(e_q^\circ X_{S_p,\sF_\infty}(p)^{\ab})=0$\textup{)} and $\mu(e_q^\circ X_{S_p,\sF_\infty}(p)^{\ab})=0$. Then $P=e_q^\circ\Omega_G$ is compact projective over $R$ and finitely generated over $\Lambda[G]$, $\mu(e_q^\circ X_{S_p,\sE_\infty}(p)^{\ab})=0$, and $P$ is free over $R=\mathbb Z_p[G]$ of rank $m_q$:
\begin{equation}\label{eq:free}
P=e_q^\circ\Omega_G\simeq R^{\,m_q},\qquad m_q:=\lambda\big(K_{2q-2}(F_\infty)^{\varepsilon_q}\big)+s_q^\circ(F).
\end{equation}
\end{theorem}

\begin{proof}
We verify conditions~\textup{(a)}--\textup{(b)} of Lemma~\ref{lem:proj} for $P=e_q^\circ\Omega_G$. By~\eqref{eq:sfsproj} and Lemma~\ref{lem:loc}, $P_G\simeq e_q^\circ X_{S,\sF_\infty}(p)^{\ab}$ is finitely generated over $\Lambda$ with no nonzero finite $\Lambda$-submodule and $\mu(P_G)=\mu(e_q^\circ X_{S_p,\sF_\infty}(p)^{\ab})=0$, verifying~\textup{(b)}. Moreover $P_G$ is $p$-torsion-free (any $p$-torsion lies in the finite $\mathbb Z_p$-module $T_\Lambda(P_G)$ and would contain a nonzero finite $\Lambda$-submodule), so its Pontryagin dual $e_{-q}^\circ H^1(X_{S,\sF_\infty}(p),D_p)$ is $p$-divisible. Combining the coefficient sequence $0\to\mathbb F_p\to D_p\xrightarrow{p}D_p\to0$ with $H^2(X_{S,\sF_\infty}(p),D_p)=0$ (Lemma~\ref{lem:h2infty}) yields $e_{-q}^\circ H^2(X_{S,\sF_\infty}(p),\mathbb F_p)=0$. Pulling back along $\iota:I_{X_{S,\sF_\infty}(p)}\to\Omega_G$ and using $\Hom_R(\Omega_G,L)\cong\Hom_{\Lambda_{X_{S,\sF_\infty}(p)}}(I_{X_{S,\sF_\infty}(p)},L)$ together with dimension shifting along the augmentation sequence~\cite[Definition~5.2.2 and Proposition~5.2.7]{NSW08} embeds $\Ext^1_R(\Omega_G,\mathbb F_p)\hookrightarrow\Ext^1_{\Lambda_{X_{S,\sF_\infty}(p)}}(I_{X_{S,\sF_\infty}(p)},\mathbb F_p)\simeq H^2(X_{S,\sF_\infty}(p),\mathbb F_p)$ compatibly with $\Delta^\circ$, whence $\Ext^1_R(P,\mathbb F_p)=0$, verifying~\textup{(a)}.

Lemma~\ref{lem:proj} therefore gives $P$ compact projective over $R$, finitely generated over $\Lambda[G]$, and $\mu(T_\Lambda(P))=0$; by~\eqref{eq:sfsproj} and~\eqref{eq:inertia}, $T_\Lambda(e_q^\circ X_{S,\sE_\infty}(p)^{\ab})\subseteq T_\Lambda(P)$ and $e_q^\circ X_{S_p,\sE_\infty}(p)^{\ab}$ is a quotient of $e_q^\circ X_{S,\sE_\infty}(p)^{\ab}$ by a $\mathbb Z_p$-free module, so $\mu(e_q^\circ X_{S_p,\sE_\infty}(p)^{\ab})=0$. Under $(\mathbf P_q)$, Theorem~\ref{thm:bridge}\textup{(ii)} and Lemma~\ref{lem:loc} give $P_G\simeq\mathbb Z_p^{m_q}$ with $m_q=\lambda(K_{2q-2}(F_\infty)^{\varepsilon_q})+s_q^\circ(F)$, so Lemma~\ref{lem:proj} yields~\eqref{eq:free}.
\end{proof}

% ============================================================================
\section{Local Tame Inertia and Induced Modules}\label{sec:local}
% ============================================================================

\begin{lemma}[Residual degree identity on cyclotomic towers]\label{lem:5.1}
Let $E/F$ be a finite Galois $p$-extension with $G=\Gal(E_\infty/F_\infty)$. For a non-$p$ finite place $v$ of $F$, compatible places $v_n\mid v$ in $F_n$ defining $v_\infty$ of $F_\infty$, and $w_n\mid v_n$ defining $w_\infty$ of $E_\infty$ inside $\overline{\mathbb Q}_\ell$, put $F_{\infty,v_\infty}=\bigcup_nF_{n,v_n}$ and $E_{\infty,w_\infty}=\bigcup_nE_{n,w_n}$. Then
\begin{equation}\label{eq:lem51-f1}
f(w_\infty/v_\infty):=[\kappa(w_\infty):\kappa(v_\infty)]=1.
\end{equation}
Consequently $G_{w_\infty}=\Gal(E_{\infty,w_\infty}/F_{\infty,v_\infty})\subseteq G$ equals the inertia group $T_{w_\infty/v_\infty}$, and
\begin{equation}\label{eq:lem51-deg}
[E_{\infty,w_\infty}:F_{\infty,v_\infty}]=e(w_\infty/v_\infty)=|T_{w_\infty/v_\infty}|.
\end{equation}
\end{lemma}

\begin{proof}
Since $\mathbb Q_\infty/\mathbb Q$ is unramified at $\ell\ne p$, $F_\infty/F$ is unramified at $v$, so $\Gamma_v=\Gal(F_{\infty,v_\infty}/F_v)\cong\Gal(\kappa(v_\infty)/\kappa(v))$. Moreover $\Frob_\ell$ acts on $\mu_{p^\infty}$ by $\ell$, with $\ell^{p-1}\in1+p\mathbb Z_p$ generating an open subgroup of $\mathbb Z_p$; since $[F_v:\mathbb Q_\ell]<\infty$, the image of $\Gamma_v$ in $\Gal(\mathbb Q_{\infty,\ell}/\mathbb Q_\ell)\cong\mathbb Z_p$ has finite index, so $\Gamma_v\cong\mathbb Z_p$ is nontrivial. Because $\Gal(\overline{\mathbb F}_\ell/\kappa(v))\cong\widehat{\mathbb Z}$ has a unique $\mathbb Z_p$-quotient, $\kappa(v_\infty)$ is the maximal pro-$p$ extension of $\kappa(v)$ and admits no nontrivial $p$-extension. For $n\gg0$ (where $E_n\cap F_\infty=F_n$ and $G_{w_n}\xrightarrow{\sim}G_{w_\infty}$), $[\kappa(w_n):\kappa(v_n)]$ is a $p$-power, so $\kappa(w_\infty)=\bigcup_{n\gg0}\kappa(w_n)$ is a finite $p$-extension of $\kappa(v_\infty)$, forcing $\kappa(w_\infty)=\kappa(v_\infty)$, i.e.\ $f(w_\infty/v_\infty)=1$. For $n\gg0$, $f(w_n/v_n)=1$ stabilizes, giving~\eqref{eq:lem51-deg} and $G_{w_\infty}=T_{w_\infty/v_\infty}$.
\end{proof}

\begin{proposition}[Local decomposition and inertia representations]\label{prop:5.2}
In the setting of Theorem~\ref{thm:free}, let $v$ be a non-$p$ finite place of $F_\infty^\circ$, and let $w$ be a place of $E_\infty^\circ$ above $v$. Then:
\begin{enumerate}[label=\textup{(\roman*)}]
\item The residue degree in $E_\infty^\circ/F_\infty^\circ$ is one, hence $G_w=T_{w/v}$ is its inertia group, a cyclic $p$-group of order $e_v:=e(w/v)$.
\item The summand of $e_q^\circ \mathrm{Loc}(E)$ over all places above $v$ is isomorphic as a $\mathbb Z_p[G]$-module to
\begin{equation}\label{eq:localrep}
\delta_{1-q,v}^\circ\,\Ind_{T_{w/v}}^G\mathbb Z_p(1).
\end{equation}
\item If $e(w/v)>1$, then $\mu_p\subset F_{\infty,v}^\circ$. In particular $\delta_{1-q,v}^\circ=1$ at every ramified non-$p$ place in Case~\textup{(I)} (where $\Delta_v=\{1\}$); in Case~\textup{(II)} with $q$ odd, $\delta_{1-q,v}^\circ=1$ at a ramified non-$p$ place precisely when $v$ splits in $F_\infty/F_\infty^+$.
\end{enumerate}
\end{proposition}

\begin{proof}
At a non-$p$ place the cyclotomic local tower is the unramified $\mathbb Z_p$-extension of a finite local field, possibly starting after a finite initial layer; its residue field admits no nontrivial finite $p$-extension. The comparison extension is therefore totally ramified locally and tame; its inertia $T_{w/v}$ is cyclic~\cite[Proposition~7.5.2 and Theorem~7.5.3]{NSW08}. A nontrivial tame $p$-inertia group in a Galois $p$-extension forces the residue field of the base to contain $\mu_p$: at a finite layer the conjugation action of Frobenius on the subgroup of order $p$ is an automorphism of order a power of $p$, necessarily trivial, so the norm is $1\bmod p$; by Hensel's lemma $\mu_p\subset F_{\infty,v}^\circ$. Tame ramification indices are preserved by unramified base change.

For a prime of $E_\infty^\circ$, the decomposition group over $F_\infty^\circ$ is $\Delta_v^\circ\times T_{w/v}$, and the cyclotomic factor on $T_{w/v}$ is trivial. The direct sum of its $\mathbb Z_p(1)$-modules is the module induced from this stabilizer to $\Delta^\circ\times G$; projecting by $e_q^\circ$ proves~\eqref{eq:localrep} by the rank-one character computation on $\Delta_v^\circ$. For $e(w/v)>1$ the restriction of $\theta$ to $\Delta_v^\circ$ is trivial, so $\delta_{1-q,v}^\circ=\one_{\psi_q^\circ|_{\Delta_v^\circ}=1}$; this gives the stated special cases, including the splitting criterion for $\chi_{F/F^+}$ in Case~\textup{(II)} with $q$ odd.
\end{proof}

\begin{remark}[Comparing with $s_q^\circ$]\label{rem:local-count}
Proposition~\ref{prop:5.2}\textup{(ii)} implies that $e_q^\circ \mathrm{Loc}(E)$ has $\mathbb Z_p$-rank $s_q^\circ(E)$, while $e_q^\circ \mathrm{Loc}(F)$ has rank $s_q^\circ(F)$; summing over the places above a fixed $v$ gives $|G|\,\delta_{1-q,v}^\circ$-many copies upstairs when $\delta_{1-q,v}^\circ=1$ (there are $|G|$ places of $E_\infty^\circ$ above $v$ if $T_{w/v}=1$, and $|G|/e(w/v)$ if $e(w/v)>1$). This is the content of the count identity~\eqref{eq:tamecount}. At the $p$-adic places one has to use the local degree $d(w/v):=[E_{\infty,w}^\circ:F_{\infty,v}^\circ]=|G_w|$ (the stabilized $e_nf_n$), which gives~\eqref{eq:wildcount}.
\end{remark}

% ============================================================================
\section{The Big Commutative Diagram, Chevalley--Weil, and Kida's Formulas}\label{sec:bigdiag}
% ============================================================================

Throughout this section we work under the hypotheses of Theorem~\ref{thm:C}: $(\mathbf P_q)$ holds and $\mu\big(K_{2q-2}(F_\infty)^{\varepsilon_q}\big)=0$, so that $\rk_\Lambda(e_q^\circ X_{S_p,\sF_\infty}(p)^{\ab})=r_q^\circ(F)=0$ and $\mu(e_q^\circ X_{S_p,\sF_\infty}(p)^{\ab})=0$. Then $e_q^\circ X_{S,\sF_\infty}(p)^{\ab}$ is $\mathbb Z_p$-free of rank $m_q:=\lambda\big(K_{2q-2}(F_\infty)^{\varepsilon_q}\big)+s_q^\circ(F)$, the module $P=e_q^\circ\Omega_G$ is free over $R=\mathbb Z_p[G]$ of rank $m_q$ by Theorem~\ref{thm:free}, and
\begin{equation}\label{eq:ses-rankzero}
0\longrightarrow e_q^\circ X_{S,\sE_\infty}(p)^{\ab}\longrightarrow e_q^\circ\Omega_G\cong\mathbb Z_p[G]^{m_q}\longrightarrow\delta_q(F)\,I_G\longrightarrow0.
\end{equation}
Coupling this relative second fundamental sequence with the arithmetic localization sequences of $\sE_\infty$ and $\sF_\infty$ yields a single diagram from which Chevalley--Weil, Kida and control follow by the snake lemma.

\subsection{The big diagram and its \texorpdfstring{$G$}{G}-coinvariant descent}\label{subsec:diagrams}

\paragraph{The big commutative diagram (Iwasawa level).}
Recall from Lemma~\ref{lem:loc} and Proposition~\ref{prop:5.2} that
\[
e_q^\circ \mathrm{Loc}(E)=\bigoplus_{\delta_{1-q,v}^\circ=1}\Ind_{T_{w/v}}^G\mathbb Z_p(1),
\qquad
e_q^\circ \mathrm{Loc}(F)=\bigoplus_{\delta_{1-q,v}^\circ=1}\mathbb Z_p(1),
\]
summed over $v\in S_{\mathrm{fin}}(F_\infty^\circ)\setminus S_p(F_\infty^\circ)$. Gluing the relative second fundamental sequence~\eqref{eq:ses-rankzero} and the localization sequence~\eqref{eq:inertia} for $E$ at the common submodule $e_q^\circ X_{S,\sE_\infty}(p)^{\ab}$ yields the commutative exact diagram
\begin{equation}\label{eq:bigdiag-glue}
\begin{tikzcd}[column sep=2.4em, row sep=2.0em]
  & 0 \arrow[d] \\
  & {e_q^\circ \mathrm{Loc}(E)} \arrow[d, "{\iota_E}"] \\
  0 \arrow[r] & {e_q^\circ X_{S,\sE_\infty}(p)^{\ab}} \arrow[r, "{\alpha_E}"] \arrow[d, "{\pi_E}"] & {e_q^\circ\Omega_G\cong\mathbb Z_p[G]^{m_q}} \arrow[r, "{\rho_E}"] & {\delta_q(F)\,I_G} \arrow[r] & 0 \\
  & {e_q^\circ X_{S_p,\sE_\infty}(p)^{\ab}} \arrow[d] \\
  & 0
\end{tikzcd}
\end{equation}
Here the horizontal row is~\eqref{eq:ses-rankzero} ($\ker(\alpha_E)=0$, $\coker(\alpha_E)\cong\delta_q(F)\,I_G$, $\ker(\rho_E)=\im(\alpha_E)=e_q^\circ X_{S,\sE_\infty}(p)^{\ab}$, $\coker(\rho_E)=0$), and the vertical column is~\eqref{eq:inertia} for $E$ ($\ker(\iota_E)=0$, $\ker(\pi_E)=\im(\iota_E)=e_q^\circ\mathrm{Loc}(E)$, $\coker(\pi_E)=0$). Dually, applying the exact contravariant functor $\Hom(-,D_p)$ and the character pairing of Theorem~\ref{thm:bridge}\textup{(i)} reverses the arrows and identifies~\eqref{eq:bigdiag-glue} with the corresponding diagram for $H^1(X_{S,-},D_p(q))^{\varepsilon_q}$.

\paragraph{Taking $G$-coinvariants: assembling the $G$-coinvariant big diagram.}
Taking $G$-homology of the horizontal sequence~\eqref{eq:ses-rankzero} using $H_1(G,e_q^\circ\Omega_G)=0$ (Theorem~\ref{thm:free}), $(e_q^\circ\Omega_G)_G\simeq e_q^\circ X_{S,\sF_\infty}(p)^{\ab}$, $H_1(G,I_G)\simeq H_2(G,\mathbb Z_p)$~\cite[Proposition~5.6.7]{NSW08}, and $(I_G)_G\simeq G^{\ab}$ (with $e_q^\circ$ acting by $\delta_q(F)$ on $G$-modules with trivial $\Delta^\circ$-action) yields the four-term exact sequence
\begin{equation}\label{eq:groupdescent}
0\longrightarrow\delta_q(F)\,H_2(G,\mathbb Z_p)\longrightarrow (e_q^\circ X_{S,\sE_\infty}(p)^{\ab})_G\xrightarrow{\ \beta_S\ } e_q^\circ X_{S,\sF_\infty}(p)^{\ab}\longrightarrow\delta_q(F)\,G^{\ab}\longrightarrow0,
\end{equation}
where $\beta_S$ is induced on abelianizations by the subgroup inclusion $X_{S,\sE_\infty}(p)\hookrightarrow X_{S,\sF_\infty}(p)$ (whose image lies in the $G$-coinvariant quotient).

We assemble the $G$-coinvariant big diagram~\eqref{eq:bigdiag-coinv} in three steps:
\begin{enumerate}[label=\textup{(\arabic*)}]
\item \emph{Horizontal rows.} The lower row is the integral localization sequence~\eqref{eq:inertia} for $F$ itself, while applying the right-exact functor $(-)_G$ to~\eqref{eq:inertia} for $E$ yields the right-exact upper row $(e_q^\circ\mathrm{Loc}(E))_G\xrightarrow{(\iota_E)_G}(e_q^\circ X_{S,\sE_\infty}(p)^{\ab})_G\xrightarrow{(\pi_E)_G}(e_q^\circ X_{S_p,\sE_\infty}(p)^{\ab})_G\to0$.
\item \emph{Vertical comparison maps and middle ladder.} Passing to $G$-coinvariants on the natural inclusions $X_{S,\sE_\infty}(p)\hookrightarrow X_{S,\sF_\infty}(p)$ and $X_{S_p,\sE_\infty}(p)\hookrightarrow X_{S_p,\sF_\infty}(p)$ defines $\beta_S$ and $\beta_{S_p}$, while the inclusion of local inertia subgroups induces $\beta_{\mathrm{loc}}:(e_q^\circ\mathrm{Loc}(E))_G\to e_q^\circ\mathrm{Loc}(F)$. By functoriality of localization, the resulting two-row ladder commutes; in particular, once we verify $\ker(\beta_{\mathrm{loc}})=0$ in~\textup{(a)} below, $\iota_F\circ\beta_{\mathrm{loc}}=\beta_S\circ(\iota_E)_G$ forces $\ker((\iota_E)_G)=0$, making the upper row short exact as well.
\item \emph{Columns and snake-lemma completion.} Placing~\eqref{eq:groupdescent} as the middle column, the local exact sequence $0\to(e_q^\circ\mathrm{Loc}(E))_G\xrightarrow{\beta_{\mathrm{loc}}}e_q^\circ\mathrm{Loc}(F)\to C_{\mathrm{loc}}\to0$ as the left column, and applying the snake lemma to the two-row ladder adjoins the top kernel row and bottom cokernel row, producing the full commutative exact diagram:
\end{enumerate}
\begin{equation}\label{eq:bigdiag-coinv}
\begin{tikzcd}[column sep=2.5em, row sep=1.9em]
  & 0 \arrow[d] & 0 \arrow[d] & 0 \arrow[d] \\
  & 0 \arrow[r] \arrow[d] & {\delta_q(F)\,H_2(G,\mathbb Z_p)} \arrow[r] \arrow[d] & {\ker(\beta_{S_p})} \arrow[d] \\
  0 \arrow[r] & {(e_q^\circ \mathrm{Loc}(E))_G} \arrow[r, "{(\iota_E)_G}"] \arrow[d, "{\beta_{\mathrm{loc}}}"] & {(e_q^\circ X_{S,\sE_\infty}(p)^{\ab})_G} \arrow[r, "{(\pi_E)_G}"] \arrow[d, "{\beta_S}"] & {(e_q^\circ X_{S_p,\sE_\infty}(p)^{\ab})_G} \arrow[r] \arrow[d, "{\beta_{S_p}}"] & 0 \\
  0 \arrow[r] & {e_q^\circ \mathrm{Loc}(F)} \arrow[r, "{\iota_F}"] \arrow[d] & {e_q^\circ X_{S,\sF_\infty}(p)^{\ab}} \arrow[r, "{\pi_F}"] \arrow[d] & {e_q^\circ X_{S_p,\sF_\infty}(p)^{\ab}} \arrow[r] \arrow[d] & 0 \\
  & {C_{\mathrm{loc}}} \arrow[r] \arrow[d] & {\delta_q(F)\,G^{\ab}} \arrow[r] \arrow[d] & {\coker(\beta_{S_p})} \arrow[r] \arrow[d] & 0 \\
  & 0 & 0 & 0
\end{tikzcd}
\end{equation}

\paragraph{Reading the diagrams.}
\begin{enumerate}[label=\textup{(\alph*)}]
\item \emph{Left column and horizontal rows.} On each local coinvariant summand of $(e_q^\circ \mathrm{Loc}(E))_G$, $\beta_{\mathrm{loc}}$ is multiplication by $e(w/v)$ after choosing compatible inertia generators (upper inertia is the subgroup of index $e(w/v)$ in lower inertia), whence
\[
\ker(\beta_{\mathrm{loc}})=0,\qquad
\coker(\beta_{\mathrm{loc}})=C_{\mathrm{loc}}\cong\bigoplus_{\substack{v\in S_{\mathrm{fin}}(F_\infty^\circ)\setminus S_p(F_\infty^\circ)\\ \delta_{1-q,v}^\circ=1}}\mathbb Z_p(1)/e(w/v)\mathbb Z_p(1).
\]
Because $S$ is finite and every non-$p$ prime splits into only finitely many places in the cyclotomic $\mathbb Z_p$-tower $F_\infty^\circ/F^\circ$ (its decomposition subgroup in $\Gamma\cong\mathbb Z_p$ is open), the index set $S_{\mathrm{fin}}(F_\infty^\circ)\setminus S_p(F_\infty^\circ)$ is finite; moreover, $e(w/v)\mid|G|<\infty$ at each $v$ (with $e(w/v)=1$ away from ramified primes), so $C_{\mathrm{loc}}$ is a finite $p$-group of order
\[
|C_{\mathrm{loc}}|=\prod_{\substack{v\in S_{\mathrm{fin}}(F_\infty^\circ)\setminus S_p(F_\infty^\circ)\\ \delta_{1-q,v}^\circ=1}}e(w/v)<\infty.
\]
For the lower row~\eqref{eq:inertia} of~\eqref{eq:bigdiag-coinv}, exactness reads
\[
\ker(\iota_F)=0,\qquad
\ker(\pi_F)=\im(\iota_F)=e_q^\circ\mathrm{Loc}(F),\qquad
\coker(\pi_F)=0.
\]
Injectivity of $\beta_{\mathrm{loc}}$ then forces $\ker((\iota_E)_G)=0$ at the left end of the upper row (which does not follow from right exactness of coinvariants alone); together with right exactness of $(-)_G$, we obtain
\[\begin{aligned}
\ker\big((\iota_E)_G\big)&=0, &
\coker\big((\iota_E)_G\big)&\cong\big(e_q^\circ X_{S_p,\sE_\infty}(p)^{\ab}\big)_G,\\
\ker\big((\pi_E)_G\big)&=\im\big((\iota_E)_G\big)\cong\big(e_q^\circ\mathrm{Loc}(E)\big)_G, &
\coker\big((\pi_E)_G\big)&=0.
\end{aligned}\]
\item \emph{Middle column.} By~\eqref{eq:groupdescent}, $\ker(\beta_S)=\delta_q(F)\,H_2(G,\mathbb Z_p)$ and $\coker(\beta_S)=\delta_q(F)\,G^{\ab}$ (so $\beta_S$ is surjective precisely when $\delta_q(F)\,G^{\ab}=0$). Since $G$ is a finite $p$-group, both $G^{\ab}$ and $H_2(G,\mathbb Z_p)$ (annihilated by $|G|$) are finite abelian $p$-groups.
\item \emph{Right column and snake-lemma bounds.} Applying the snake lemma to the two-row ladder in~\eqref{eq:bigdiag-coinv} couples the left and middle columns into the five-term exact sequence
\begin{equation}\label{eq:snake-betaSp}
0\longrightarrow \delta_q(F)\,H_2(G,\mathbb Z_p)\longrightarrow \ker(\beta_{S_p})\xrightarrow{\ \partial\ } C_{\mathrm{loc}}
\xrightarrow{\ \delta\ } \delta_q(F)\,G^{\ab}\longrightarrow \coker(\beta_{S_p})\longrightarrow 0.
\end{equation}
Reading~\eqref{eq:snake-betaSp} from left to right shows that both $\ker(\beta_{S_p})$ and $\coker(\beta_{S_p})$ are finite (since $C_{\mathrm{loc}}$, $H_2(G,\mathbb Z_p)$, and $G^{\ab}$ are all finite, and independent of the layer $n$), with explicit bounds:
\begin{itemize}
\item $\ker(\beta_{S_p})$ is an extension of $\im(\partial)=\ker(\delta)\subseteq C_{\mathrm{loc}}$ by $\delta_q(F)\,H_2(G,\mathbb Z_p)$, hence
\[
|\ker(\beta_{S_p})|
= |H_2(G,\mathbb Z_p)|^{\delta_q(F)}\,|\ker(\delta)|
\le |H_2(G,\mathbb Z_p)|^{\delta_q(F)}\prod_{\substack{v\nmid p\\ \delta_{1-q,v}^\circ=1}}e(w/v);
\]
\item $\coker(\beta_{S_p})\cong(\delta_q(F)\,G^{\ab})/\im(\delta)$ is a quotient of $\delta_q(F)\,G^{\ab}$, hence
\[
|\coker(\beta_{S_p})|
= \frac{|G^{\ab}|^{\delta_q(F)}}{|\im(\delta)|}
\le |G^{\ab}|^{\delta_q(F)}.
\]
\end{itemize}
In particular, since $|\ker(\delta)|\,|\im(\delta)|=|C_{\mathrm{loc}}|$, the product satisfies
\[
|\ker(\beta_{S_p})|\,|\coker(\beta_{S_p})|
= \big(|G^{\ab}|\,|H_2(G,\mathbb Z_p)|\big)^{\delta_q(F)}\prod_{\substack{v\nmid p\\ \delta_{1-q,v}^\circ=1}}e(w/v),
\]
and when $\delta_q(F)=0$ we have $\coker(\beta_{S_p})=0$ and $\ker(\beta_{S_p})\xrightarrow{\sim}C_{\mathrm{loc}}$. Combining~\eqref{eq:snake-betaSp} with Lemma~\ref{lem:iwasawa-descent} and Theorem~\ref{thm:bridge} yields finite-layer control at once (Corollary~\ref{cor:control-diag}); meanwhile, at the Iwasawa level~\eqref{eq:bigdiag-glue}, tensoring~\eqref{eq:ses-rankzero} and~\eqref{eq:inertia} for $E$ with $\mathbb Q_p$ splits off the arithmetic Chevalley--Weil and Kida formulas (\S\ref{subsec:cw}).
\end{enumerate}

\begin{lemma}[Abstract $\Lambda$-module finite-layer descent]\label{lem:iwasawa-descent}
Let $\Gamma=\overline{\langle\gamma_0\rangle}\cong\mathbb Z_p$, $\Lambda=\mathbb Z_p[[\Gamma]]$, and $\Gamma_n:=\Gamma^{p^n}=\overline{\langle\gamma_0^{p^n}\rangle}$ with $\omega_n:=\gamma_0^{p^n}-1$. Let $f:M'\to M$ be a quasi-isomorphism of finitely generated torsion $\Lambda$-modules \textup{(}i.e.\ a $\Lambda$-homomorphism with finite kernel $K:=\ker(f)$ and finite cokernel $C:=\coker(f)$\textup{)}. Suppose that $M$ has no nonzero finite $\Lambda$-submodule and that $M_{\Gamma_n}$ is finite for every $n\ge0$. Then:
\begin{enumerate}[label=\textup{(\roman*)}]
\item For every $n\ge0$, one has $M^{\Gamma_n}=0$, and the induced finite-layer map $f_n:M'_{\Gamma_n}\to M_{\Gamma_n}$ has finite kernel and cokernel satisfying
\[
\coker(f_n)\cong C_{\Gamma_n},\qquad
|\coker(f_n)|\le |C|,\qquad
|\ker(f_n)|\le |K_{\Gamma_n}|\,|C^{\Gamma_n}|\le |K|\,|C|.
\]
In particular, $M'_{\Gamma_n}$ is also finite for every $n\ge0$.
\item If moreover $M'=N_G$ for a compact $\Lambda[G]$-module $N$ \textup{(}with $G$ a finite group commuting with $\Gamma$\textup{)}, then dualizing $f_n:(N_{\Gamma_n})_G\cong(N_G)_{\Gamma_n}\to M_{\Gamma_n}$ gives a finite-layer descent map $f_n^*:(M_{\Gamma_n})^*\to\big((N_{\Gamma_n})^*\big)^G$ satisfying
\[
|\ker(f_n^*)|\le |\coker(f)|,\qquad
|\coker(f_n^*)|\le |\ker(f)|\,|\coker(f)|.
\]
\end{enumerate}
\end{lemma}

\begin{proof}
\emph{Part~\textup{(i)}.} By the structure theorem for finitely generated torsion $\Lambda$-modules~\cite[Theorem~5.3.8]{NSW08} (see also~\cite[Theorem~13.12]{Wash97}), since $M$ has no nonzero finite $\Lambda$-submodule, $M$ embeds into an elementary torsion $\Lambda$-module $\mathcal E=\bigoplus_{i=1}^s\Lambda/(f_i)$ ($0\ne f_i\in\Lambda$) with finite cokernel. Because $M_{\Gamma_n}=M/\omega_n M$ is finite, $\mathcal E/\omega_n\mathcal E=\bigoplus_{i=1}^s\Lambda/(f_i,\omega_n)$ is also finite; since $\Lambda\cong\mathbb Z_p[[T]]$ is a two-dimensional regular local UFD~\cite[(5.3.4) and Proposition~5.3.5]{NSW08} (cf.~\cite[Theorem~7.3 and \S 13.2]{Wash97}), this forces $\gcd(f_i,\omega_n)=1$ in $\Lambda$ for every $i$. Hence $\omega_n$ acts injectively on $\mathcal E$, giving $M^{\Gamma_n}\subseteq \mathcal E^{\Gamma_n}=0$.

Factor $f$ through $I:=\im(f)$ as $M'\xrightarrow{\,p\,}I\xrightarrow{\,q\,}M$, yielding two commutative diagrams with exact rows under multiplication by $\omega_n$:
\[
\begin{tikzcd}[column sep=1.5em, row sep=1.8em]
  0 \arrow[r] & K \arrow[r] \arrow[d, "{\omega_n}"] & M' \arrow[r, "{p}"] \arrow[d, "{\omega_n}"] & I \arrow[r] \arrow[d, "{\omega_n}"] & 0 \\
  0 \arrow[r] & K \arrow[r] & M' \arrow[r, "{p}"] & I \arrow[r] & 0
\end{tikzcd}
\qquad\text{and}\qquad
\begin{tikzcd}[column sep=1.5em, row sep=1.8em]
  0 \arrow[r] & I \arrow[r, "{q}"] \arrow[d, "{\omega_n}"] & M \arrow[r] \arrow[d, "{\omega_n}"] & C \arrow[r] \arrow[d, "{\omega_n}"] & 0 \\
  0 \arrow[r] & I \arrow[r, "{q}"] & M \arrow[r] & C \arrow[r] & 0.
\end{tikzcd}
\]
Applying the snake lemma to both diagrams and using $M^{\Gamma_n}=0$ gives exact sequences
\[
K_{\Gamma_n}\longrightarrow M'_{\Gamma_n}\xrightarrow{\ p_n\ } I_{\Gamma_n}\longrightarrow 0,
\qquad
0\longrightarrow C^{\Gamma_n}\longrightarrow I_{\Gamma_n}\xrightarrow{\ q_n\ } M_{\Gamma_n}\longrightarrow C_{\Gamma_n}\longrightarrow 0,
\]
so $|\ker(p_n)|\le |K_{\Gamma_n}|\le |K|$, $\ker(q_n)\cong C^{\Gamma_n}$, and $\coker(q_n)\cong C_{\Gamma_n}$. For the composite $f_n=q_n\circ p_n:M'_{\Gamma_n}\to M_{\Gamma_n}$, consider the commutative diagram with exact rows
\[
\begin{tikzcd}[column sep=2.2em, row sep=1.9em]
  0 \arrow[r] & \ker(p_n) \arrow[r] \arrow[d] & M'_{\Gamma_n} \arrow[r, "{p_n}"] \arrow[d, "{f_n}"] & I_{\Gamma_n} \arrow[r] \arrow[d, "{q_n}"] & 0 \\
  0 \arrow[r] & 0 \arrow[r] & M_{\Gamma_n} \arrow[r, "{\id}"] & M_{\Gamma_n} \arrow[r] & 0.
\end{tikzcd}
\]
Applying the snake lemma to this two-row ladder yields the exact sequence
\[
0\longrightarrow \ker(p_n)\longrightarrow \ker(f_n)\longrightarrow \ker(q_n)\longrightarrow 0
\longrightarrow \coker(f_n)\longrightarrow \coker(q_n)\longrightarrow 0.
\]
Hence $\coker(f_n)\cong\coker(q_n)\cong C_{\Gamma_n}$ has order $|\coker(f_n)|=|C_{\Gamma_n}|\le |C|$, and $|\ker(f_n)|=|\ker(p_n)|\,|\ker(q_n)|\le |K_{\Gamma_n}|\,|C^{\Gamma_n}|\le |K|\,|C|$. Finiteness of $M'_{\Gamma_n}$ is standard since $f$ is a quasi-isomorphism and $M_{\Gamma_n}$ is finite (and also follows directly from the finiteness of $\ker(f_n)$ and $\coker(f_n)$).

\emph{Part~\textup{(ii)}.} Since $G$ commutes with $\Gamma$, one has $(N_G)_{\Gamma_n}\cong(N_{\Gamma_n})_G$. Because $M_{\Gamma_n}$ and $(N_{\Gamma_n})_G$ are finite, Pontryagin duality gives $\big((N_{\Gamma_n})_G\big)^*\cong\big((N_{\Gamma_n})^*\big)^G$ and swaps the kernel and cokernel of $f_n$, giving the stated bounds for $f_n^*$.
\end{proof}

\begin{corollary}[Finite-layer control from the coinvariant diagram]\label{cor:control-diag}
Under the standing hypotheses of this section \textup{(}namely $(\mathbf P_q)$, Convention~\ref{conv:sync}, and $\mu\big(K_{2q-2}(F_\infty)^{\varepsilon_q}\big)=0$\textup{)}, for every $n\ge0$ the restriction map
\[
j_n:K_{2q-2}(\mathcal O_{F_n})\{p\}^{\varepsilon_q}\longrightarrow K_{2q-2}(\mathcal O_{E_n})\{p\}^{\varepsilon_q,\,G}
\]
satisfies
\begin{equation}\label{eq:kerbound-diag}
|\ker j_n|\le |G^{\ab}|^{\delta_q(F)},\qquad
|\coker j_n|\le \big(|G^{\ab}|\,|H_2(G,\mathbb Z_p)|\big)^{\delta_q(F)}
\prod_{\substack{v\nmid p\\ \delta_{1-q,v}^\circ=1}}e(w/v).
\end{equation}
In particular $j_n$ is injective for all $n$ when $\delta_q(F)=0$, and an isomorphism for all $n$ when, moreover, $E/F$ is unramified outside $p$.
\end{corollary}

\begin{proof}
Put $N:=(e_q^\circ X_{S_p,\sE_\infty}(p)^{\ab})(-q)$, $M:=(e_q^\circ X_{S_p,\sF_\infty}(p)^{\ab})(-q)$, and $f:=\beta_{S_p}(-q):N_G\to M$. By Theorem~\ref{thm:bridge}\textup{(ii)} and the functoriality of the Kummer--Bockstein pairing under restriction, the dual finite-layer map $f_n^*:(M_{\Gamma_n})^*\to\big((N_{\Gamma_n})^*\big)^G$ in Lemma~\ref{lem:iwasawa-descent}\textup{(ii)} identifies with $j_n:K_{2q-2}(\mathcal O_{F_n})\{p\}^{\varepsilon_q}\to K_{2q-2}(\mathcal O_{E_n})\{p\}^{\varepsilon_q,\,G}$. Consequently, Lemma~\ref{lem:iwasawa-descent}\textup{(ii)} immediately gives $|\ker j_n|\le|\coker(f)|$ and $|\coker j_n|\le|\ker(f)|\,|\coker(f)|$ once we verify its hypotheses and compute the orders of $\ker(f)$ and $\coker(f)$.

First, $N$ is a compact $\Lambda[G]$-module ($G$ commutes with $\Gamma$ by Convention~\ref{conv:sync}) and $N_G, M$ are finitely generated $\Lambda$-modules; under $(\mathbf P_q)$ both $N_G$ and $M$ are $\Lambda$-torsion (Lemma~\ref{lem:rank-eigenspace}). By Theorem~\ref{thm:bridge}\textup{(ii)}, $M_{\Gamma_n}$ is finite for every $n\ge0$, and by Theorem~\ref{thm:iwasawa-rank} and Lemma~\ref{lem:loc}, $M$ has no nonzero finite $\Lambda$-submodule. Second, since the Tate twist $(-q)$ preserves the underlying abelian groups and hence the orders of finite modules,~\eqref{eq:snake-betaSp} and the bounds in~\textup{(c)} above show that $f=\beta_{S_p}(-q)$ is a quasi-isomorphism with
\[\begin{aligned}
|\ker(f)| &= |\ker(\beta_{S_p})| \le |H_2(G,\mathbb Z_p)|^{\delta_q(F)}\prod_{\substack{v\nmid p\\ \delta_{1-q,v}^\circ=1}}e(w/v),\\
|\coker(f)| &= |\coker(\beta_{S_p})| \le |G^{\ab}|^{\delta_q(F)},\\
|\ker(f)|\,|\coker(f)| &= |\ker(\beta_{S_p})|\,|\coker(\beta_{S_p})|
= \big(|G^{\ab}|\,|H_2(G,\mathbb Z_p)|\big)^{\delta_q(F)}\prod_{\substack{v\nmid p\\ \delta_{1-q,v}^\circ=1}}e(w/v).
\end{aligned}\]
Substituting these into Lemma~\ref{lem:iwasawa-descent}\textup{(ii)} yields~\eqref{eq:kerbound-diag}. In particular, when $\delta_q(F)=0$ and all $e(w/v)=1$, both bounds equal $1$.
\end{proof}

\begin{remark}[Removing the $\mu=0$ hypothesis and cyclotomic control]\label{rem:mu-free-control}
Two remarks clarify the role of the hypotheses in Corollary~\ref{cor:control-diag}:
\begin{enumerate}[label=\textup{(\alph*)}]
\item \emph{Cyclotomic versus Galois control.} Along the cyclotomic $\mathbb Z_p$-tower $F_\infty/F_n$ itself, Theorem~\ref{thm:bridge} already furnishes exact control under $(\mathbf P_q)$: since $q\ge2$ implies $H^1(\Gamma_n,D_p(q))=0$ and the divisible Bockstein term vanishes in rank zero, $K_{2q-2}(\mathcal O_{F_n})\{p\}^{\varepsilon_q}\xrightarrow{\sim} \big(\varinjlim_m K_{2q-2}(\mathcal O_{F_m})\{p\}^{\varepsilon_q}\big)^{\Gamma_n}$ is an isomorphism at every layer $n\ge0$. Corollary~\ref{cor:control-diag} instead compares $F_n$ with $E_n^G$ along the finite $p$-extension $E_n/F_n$.
\item \emph{Eliminating $\mu=0$.} Note that Lemma~\ref{lem:iwasawa-descent} itself does not require $\mu=0$; the hypothesis $\mu\big(K_{2q-2}(F_\infty)^{\varepsilon_q}\big)=0$ enters Corollary~\ref{cor:control-diag} only through the $\mathbb Z_p[G]$-freeness of $e_q^\circ\Omega_G$ (Theorem~\ref{thm:free}) used to build~\eqref{eq:bigdiag-coinv}. In fact, the exact same uniform bounds~\eqref{eq:kerbound-diag} remain valid under $(\mathbf P_q)$ and Convention~\ref{conv:sync} alone, \emph{without} assuming $\mu\big(K_{2q-2}(F_\infty)^{\varepsilon_q}\big)=0$. The proof bypasses $e_q^\circ\Omega_G$ by working directly at finite layer $n$ for a finite set $S\supseteq S_p(F)\cup S_\infty(F)\cup S_{\mathrm{ram}}(E/F)$: under $(\mathbf P_q)$, one has $H^1(X_{S,\sE_n},\mathbb Q_p(q))^{\varepsilon_q}=0$, so $C_n:=H^1(X_{S,\sE_n},\mathbb Z_p(q))^{\varepsilon_q}\simeq H^0(\sE_n,D_p(q))^{\varepsilon_q}$ is finite cyclic with trivial $G$-action (and $C_n=0$ when $\delta_q(F)=0$). Thus the Hochschild--Serre spectral sequence for $1\to X_{S,\sE_n}\to X_{S,\sF_n}\to G\to1$ degenerates into
\[
0\to H^1(G,C_n)\to H^2\big(X_{S,F_n},\mathbb Z_p(q)\big)^{\varepsilon_q}\xrightarrow{\,\res_n\,} H^2\big(X_{S,E_n},\mathbb Z_p(q)\big)^{\varepsilon_q,\,G}\to H^2(G,C_n)\to0,
\]
giving $|\ker\res_n|\le|G^{\ab}|^{\delta_q(F)}$ and $|\coker\res_n|\le(|G^{\ab}|\,|H_2(G,\mathbb Z_p)|)^{\delta_q(F)}$. Comparing $S$ with $S_p$ via the Gysin localization sequences $0\to K_{2q-2}(\mathcal O_{K_n})\{p\}^{\varepsilon_q}\to H^2(X_{S,K_n},\mathbb Z_p(q))^{\varepsilon_q}\to B_{K_n}\to0$ ($K\in\{F,E\}$) and applying the snake lemma, the kernel of the local residue map $B_{F_n}\to B_{E_n}^G$ at each surviving non-$p$ place $v\nmid p$ ($\delta_{1-q,v}^\circ=1$) is killed by $e(w/v)$, yielding~\eqref{eq:kerbound-diag} without any $\mu=0$ assumption.
\end{enumerate}
\end{remark}

\subsection{Poitou--Tate and the wild kernel}\label{subsec:PT}

For every finite layer $\sK_n$ ($\sK=\sF$ or $\sE$), global duality and the definition of the wild kernel give, before projection,
\begin{equation}\label{eq:PT}
0\to WK_{2q-2}^{\et}(\sK_n)\to H^2(X_{S_p,\sK_n},\mathbb Z_p(q))
\to\bigoplus_{u\mid p}H^2(\sK_{n,u},\mathbb Z_p(q))
\to H^0(\sK_n,D_p(1-q))^*\to0.
\end{equation}
The last map is surjective by the Poitou--Tate sequence~\cite[Theorem~8.6.10]{NSW08} in odd characteristic coefficients (see also~\cite[\S 1]{KM00} and~\cite[\S 0]{NQD01}); local Tate duality~\cite[Theorem~7.2.6]{NSW08} identifies $H^2(\sK_{n,u},\mathbb Z_p(q))$ with $H^0(\sK_{n,u},D_p(1-q))^*$. Projection to $(-)^{\varepsilon_q}$ is exact, and has rank-one limiting contribution at a base prime $v\in S_p(K_\infty^\circ)$ precisely when $\delta_{1-q,v}^\circ=1$; the global term contributes one precisely when $\delta_{1-q,0}^\circ=1$. Thus, unconditionally,
\begin{equation}\label{eq:wkdiff}
\begin{aligned}
\mu\big(WK_{2q-2}^{\et}(K_\infty)^{\varepsilon_q}\big) &= \mu\big(K_{2q-2}(K_\infty)^{\varepsilon_q}\big),\\
\lambda\big(WK_{2q-2}^{\et}(K_\infty)^{\varepsilon_q}\big) &= \lambda\big(K_{2q-2}(K_\infty)^{\varepsilon_q}\big)-c_p^\circ(K)+\delta_{1-q,0}^\circ.
\end{aligned}
\end{equation}
Moreover, inverse limits in~\eqref{eq:PT} are exact (the finite groups form Mittag--Leffler systems). At the upper field the local lattice for $v\in S_p(F_\infty^\circ)$ is $\delta_{1-q,v}^\circ\Ind_{G_w}^G\mathbb Z_p$ as a $G$-module, and the global lattice is $\delta_{1-q,0}^\circ\mathbb Z_p$ with trivial action. Hence, when $\mu\big(K_{2q-2}(E_\infty)^{\varepsilon_q}\big)=0$, the finite-dimensional rational representations satisfy
\begin{equation}\label{eq:wkrep}
\begin{aligned}
\big[\mathcal{WK}_{2q-2}^{\et}(E_\infty)^{\varepsilon_q}\otimes_{\mathbb Z_p}\mathbb Q_p\big]
&= \big[\mathcal K_{2q-2}(E_\infty)^{\varepsilon_q}\otimes_{\mathbb Z_p}\mathbb Q_p\big] \\
&\quad - \sum_{v\in S_p(F_\infty^\circ)}\delta_{1-q,v}^\circ\big[\Ind_{G_w}^G\mathbf 1_{G_w}\big] + \delta_{1-q,0}^\circ[\mathbb Q_p].
\end{aligned}
\end{equation}
There is no assumption of a zero global term outside $(\mathbf P_q)$ (under $(\mathbf P_q)$ one has $\delta_{1-q,0}^\circ=0$).

\subsection{The arithmetic Chevalley--Weil formula}\label{subsec:cw}

Let $R_{\mathbb Q_p}(G)$ be the representation ring of finite-dimensional $\mathbb Q_p[G]$-modules; write $[V]$ for the class of $V$, $\pi_1=[\mathbb Q_p]$ and $\pi_G=[\mathbb Q_p[G]]$. By Maschke's theorem for $\mathbb Q_p[G]$, equality of classes of actual representations implies isomorphism. All permutation representations below are self-dual, and $\pi_1$, $\pi_G$, $\pi_v:=[\Ind_{T_{w/v}}^G\mathbf 1_{T_{w/v}}]$ are permutation representations. Put also $\pi'_v:=[\Ind_{T_{w/v}}^G(\pi_{T_{w/v}}-\mathbf 1_{T_{w/v}})]=\pi_G-\pi_v$.

\begin{theorem}[Arithmetic Chevalley--Weil representation formula]\label{thm:5.3}
Under $(\mathbf P_q)$ and $\mu\big(K_{2q-2}(F_\infty)^{\varepsilon_q}\big)=0$, one has $\mu\big(K_{2q-2}(E_\infty)^{\varepsilon_q}\big)=\mu\big(WK_{2q-2}^{\et}(E_\infty)^{\varepsilon_q}\big)=0$ and, in $R_{\mathbb Q_p}(G)$,
\begin{equation}\label{eq:thm53-cw}
\begin{aligned}
\big[\mathcal K_{2q-2}(E_\infty)^{\varepsilon_q}\otimes_{\mathbb Z_p}\mathbb Q_p\big]
&=\Big(\lambda\big(K_{2q-2}(F_\infty)^{\varepsilon_q}\big)-\delta_q(F)\Big)\,\pi_G+\delta_q(F)\,\pi_1 \\
&\qquad+\sum_{\substack{v\in S_{\mathrm{fin}}(F_\infty^\circ)\setminus S_p(F_\infty^\circ)\\ \delta_{1-q,v}^\circ=1}}\pi'_v.
\end{aligned}
\end{equation}
The class also equals $\big[V_q(E_\infty)\big]$, where $V_q(E_\infty):=(e_q^\circ X_{S_p,\sE_\infty}(p)^{\ab})\otimes_{\mathbb Z_p}\mathbb Q_p$. For an absolutely irreducible representation $V\in\Irr(G)$ over $\overline{\mathbb Q}_p$ its multiplicity $\mu_V$ is
\begin{equation}\label{eq:multiplicity}
\begin{aligned}
\mu_V&=\Big(\lambda\big(K_{2q-2}(F_\infty)^{\varepsilon_q}\big)-\delta_q(F)\Big)\dim V+\delta_q(F)\,\mu_V(\mathbf 1_G) \\
&\qquad+\sum_{\substack{v\in S_{\mathrm{fin}}(F_\infty^\circ)\setminus S_p(F_\infty^\circ)\\ \delta_{1-q,v}^\circ=1}}\big(\dim V-\dim V^{T_{w/v}}\big).
\end{aligned}
\end{equation}
For $\mathcal{WK}_{2q-2}^{\et}(E_\infty)^{\varepsilon_q}\otimes_{\mathbb Z_p}\mathbb Q_p$ one adds the virtual sum $-\sum_{v\in S_p(F_\infty^\circ)}\delta_{1-q,v}^\circ[\Ind_{G_w}^G\mathbf 1_{G_w}]$ to~\eqref{eq:thm53-cw}.
\end{theorem}

\begin{proof}
Theorem~\ref{thm:free} gives the $\mu$-vanishing and the free $R$-module $e_q^\circ\Omega_G$ of rank $m_q=\lambda\big(K_{2q-2}(F_\infty)^{\varepsilon_q}\big)+s_q^\circ(F)$. Tensor~\eqref{eq:ses-rankzero} with $\mathbb Q_p$ and split using $\mathbb Q_p[G]\cong\pi_1\oplus(I_G\otimes\mathbb Q_p)$:
\[
\big[(e_q^\circ X_{S,\sE_\infty}(p)^{\ab})\otimes_{\mathbb Z_p}\mathbb Q_p\big]
=\Big(\lambda\big(K_{2q-2}(F_\infty)^{\varepsilon_q}\big)+s_q^\circ(F)-\delta_q(F)\Big)\,\pi_G+\delta_q(F)\,\pi_1.
\]
Subtract the local representation~\eqref{eq:localrep} via~\eqref{eq:inertia}: $\sum_{\delta_{1-q,v}^\circ=1}\pi_v$ with $\pi_v=[\Ind_{T_{w/v}}^G\mathbf 1_{T_{w/v}}]$, and unramified local primes cancel. Since $e_q^\circ X_{S,\sE_\infty}(p)^{\ab}$ is an extension of $e_q^\circ X_{S_p,\sE_\infty}(p)^{\ab}$ by $e_q^\circ \mathrm{Loc}(E)$, this proves~\eqref{eq:thm53-cw} for $V_q(E_\infty)=(e_q^\circ X_{S_p,\sE_\infty}(p)^{\ab})\otimes_{\mathbb Z_p}\mathbb Q_p$. Each representation on the right is a permutation representation or a difference of two; the resulting class is self-dual, so $V_q(E_\infty)\simeq V_q(E_\infty)^\vee$. Corollary~\ref{cor:adjoint} identifies $\mathcal K_{2q-2}(E_\infty)^{\varepsilon_q}\otimes_{\mathbb Z_p}\mathbb Q_p$ with the same $G$-module (via $\mathcal K_{2q-2}(E_\infty)^{\varepsilon_q}\otimes_{\mathbb Z_p}\mathbb Q_p\simeq V_q(E_\infty)^\vee$), so it has the same class. Frobenius reciprocity gives~\eqref{eq:multiplicity}; this is a multiplicity computation, not a reconstruction of a general $G$-set from its permutation character. Finally~\eqref{eq:wkrep} and $\delta_{1-q,0}^\circ=0$ under $(\mathbf P_q)$ complete the proof.
\end{proof}

\begin{corollary}[Numerical Kida formulas]\label{cor:kida}
Under the assumptions of Theorem~\ref{thm:5.3},
\begin{align}
\lambda\big(K_{2q-2}(E_\infty)^{\varepsilon_q}\big)-\delta_q(E)
  &= [E_\infty:F_\infty]\Big(\lambda\big(K_{2q-2}(F_\infty)^{\varepsilon_q}\big)-\delta_q(F)\Big)\nonumber\\
  &\quad +\sum_{w\nmid p}\delta_{1-q,v}^\circ\big(e(w/v)-1\big),\label{eq:kida}\\
\lambda\big(WK_{2q-2}^{\et}(E_\infty)^{\varepsilon_q}\big)-\delta_q(E)
  &= [E_\infty:F_\infty]\Big(\lambda\big(WK_{2q-2}^{\et}(F_\infty)^{\varepsilon_q}\big)-\delta_q(F)\Big)\nonumber\\
  &\quad +\sum_{w\nmid p}\delta_{1-q,v}^\circ\big(e(w/v)-1\big)+\sum_{w\mid p}\delta_{1-q,v}^\circ\big(d(w/v)-1\big),\label{eq:kidawk}
\end{align}
where at every ramified non-$p$ place $w\mid v$ ($e(w/v)>1$),
\[
\delta_{1-q,v}^\circ =
\begin{cases}
1, & \text{Case~\textup{(I)}, or Case~\textup{(II)} with $q$ even},\\
1, & \text{Case~\textup{(II)} with $q$ odd and $v$ splits in $F_\infty/F_\infty^+$},\\
0, & \text{otherwise}.
\end{cases}
\]
These formulas hold for any finite Galois $p$-group $G$ (no linear-disjointness assumption on the original base fields is needed after the synchronization of Convention~\ref{conv:sync}).
\end{corollary}

\begin{proof}
Take dimensions in~\eqref{eq:thm53-cw}: since $\dim\pi_G=|G|=[E_\infty:F_\infty]$, $\dim\pi_1=1$, $\delta_q(E)=\delta_q(F)$, and $\dim\pi'_v=|G|-[G:T_{w/v}]$, we get
\[\begin{aligned}
\lambda\big(K_{2q-2}(E_\infty)^{\varepsilon_q}\big)
&= \Big(\lambda\big(K_{2q-2}(F_\infty)^{\varepsilon_q}\big)-\delta_q(F)\Big)|G|+\delta_q(F) \\
&\quad +\sum_{v\nmid p}\delta_{1-q,v}^\circ\big(|G|-[G:T_{w/v}]\big).
\end{aligned}\]
By~\eqref{eq:tamecount}, $|G|\,s_q^\circ(F)-s_q^\circ(E)=\sum_{w\nmid p}\delta_{1-q,v}^\circ(e(w/v)-1)$, so the right-hand side equals
\[
|G|\Big(\lambda\big(K_{2q-2}(F_\infty)^{\varepsilon_q}\big)-\delta_q(F)\Big)+\delta_q(E)+\sum_{w\nmid p}\delta_{1-q,v}^\circ\big(e(w/v)-1\big),
\]
proving~\eqref{eq:kida}. The evaluation of $\delta_{1-q,v}^\circ$ at ramified non-$p$ places follows directly from Proposition~\ref{prop:5.2}\textup{(iii)}. Equation~\eqref{eq:wkdiff} together with~\eqref{eq:wildcount} and $\delta_{1-q,0}^\circ=0$ proves~\eqref{eq:kidawk}. (The arithmetic $\lambda$-invariant of the wild kernel equals $\lambda$ of the corresponding module by Theorem~\ref{thm:bridge} applied to the Poitou--Tate sequence.)
\end{proof}

\subsection{Inductive argument for arbitrary finite \texorpdfstring{$p$}{p}-extensions}\label{subsec:p-induction}

Although Corollary~\ref{cor:kida} is already established directly for every finite Galois $p$-group $G$ via the free $R$-module $e_q^\circ\Omega_G$, the general-$G$ Kida formulas~\eqref{eq:kida}--\eqref{eq:kidawk} can also be deduced directly from the cyclic degree-$p$ case by induction along a central chief series.

\begin{lemma}[Central chief series and fiber local-degree identity]\label{lem:p-induction-prep}
Let $E/F$ be an arbitrary finite Galois $p$-extension with $G=\Gal(E_\infty/F_\infty)$ of order $p^k$ ($k\ge0$), and write $d(w/v):=[E_{\infty,w}^\circ:F_{\infty,v}^\circ]=|G_w|$ for the local degree at the infinite layer \textup{(}equal to the stabilized $e_nf_n$ at finite layers\textup{)}.
\begin{enumerate}[label=\textup{(\roman*)}]
\item \textbf{Central chief series.} $G$ admits a normal series $\{1\}=N_0\triangleleft N_1\triangleleft\cdots\triangleleft N_k=G$ with $N_i\trianglelefteq G$, $N_{i+1}/N_i\le Z(G/N_i)$, and $N_{i+1}/N_i\cong\mathbb Z/p\mathbb Z$. The fixed fields $K_\infty^{(i)}:=E_\infty^{N_{k-i}}$ form a tower $F_\infty=K_\infty^{(0)}\subset\cdots\subset K_\infty^{(k)}=E_\infty$ of cyclic degree-$p$ steps, and under the hypotheses of Theorem~\ref{thm:5.3} each intermediate field inherits $(\mathbf P_q)$ and $\mu=0$.
\item \textbf{Fiber local-degree identity.} Suppose $k\ge1$ and put $L_\infty:=K_\infty^{(k-1)}=E_\infty^{N_1}$ \textup{(}so $[E_\infty:L_\infty]=p$\textup{)}. For any place $w'$ of $L_\infty^\circ$ over a place $v$ of $F_\infty^\circ$,
\begin{equation}\label{eq:fiber-identity}
\delta_{1-q,v}^\circ\Big[p\big(d(w'/v)-1\big)+\sum_{w\mid w'}\big(d(w/w')-1\big)\Big]=\sum_{w\mid w'}\delta_{1-q,v}^\circ\big(d(w/v)-1\big),
\end{equation}
with $\delta_{1-q,v}^\circ$ the weight of the base place $v$ \textup{(}specializing to $d=e$ when $v\nmid p$\textup{)}.
\end{enumerate}
\end{lemma}

\begin{proof}
For~\textup{(i)}, we argue by induction on $k\ge0$: for $k\ge2$ the class equation shows $p\mid|Z(G)|$, yielding a central subgroup $N_1\cong\mathbb Z/p\mathbb Z$; pulling back a central chief series of $G/N_1$ gives $\{N_i\}$, and $K_\infty^{(i)}:=E_\infty^{N_{k-i}}$ satisfies $\Gal(K_\infty^{(i+1)}/K_\infty^{(i)})\cong N_{k-i}/N_{k-i-1}\cong\mathbb Z/p\mathbb Z$. Each $K_\infty^{(i)}$ inherits $(\mathbf P_q)$: in Case~\textup{(I)} it is totally real since $[K_\infty^{(i)}:F_\infty]=p^i$ is odd, and in Case~\textup{(II)} complex conjugation $J$ commutes with $G$; moreover $\mu=0$ propagates step-by-step from $F_\infty$ to $E_\infty$ by Theorem~\ref{thm:free}.

For~\textup{(ii)}, the auxiliary group has order prime to $p$ and the local decomposition group is the direct product of the two projections, so the weight $\delta_{1-q,v}^\circ$ is unchanged along the tower and it suffices to multiply the unweighted identity by $\delta_{1-q,v}^\circ$. At the infinite level, where splitting has stabilized and $d(w/v)=d(w/w')d(w'/v)$, either $w'$ splits into $p$ places $w_1,\dots,w_p$ of $E_\infty^\circ$ (so $d(w_j/w')=1$, $d(w_j/v)=d(w'/v)$, and both sides equal $p(d(w'/v)-1)$), or $w'$ has a unique extension $w$ (so $d(w/w')=p$, $d(w/v)=p\,d(w'/v)$, and $p(d(w'/v)-1)+(p-1)=d(w/v)-1$). This proves~\eqref{eq:fiber-identity}.
\end{proof}

\begin{proposition}[Kida formulas for arbitrary finite $p$-extensions by induction]\label{prop:p-induction}
Under the hypotheses of Theorem~\ref{thm:5.3}, assuming only the cyclic degree-$p$ case of Corollary~\ref{cor:kida}, the numerical Kida formulas~\eqref{eq:kida}--\eqref{eq:kidawk} hold for every finite Galois $p$-extension $E/F$.
\end{proposition}

\begin{proof}
We induct on $k\ge0$, where $|G|=p^k$; the case $k=0$ is trivial and $k=1$ is the cyclic degree-$p$ instance of Corollary~\ref{cor:kida}. For $k\ge2$, let $L_\infty:=K_\infty^{(k-1)}$ be as in Lemma~\ref{lem:p-induction-prep}\textup{(i)}, which inherits $(\mathbf P_q)$ and $\mu=0$. Substituting the inductive formula~\eqref{eq:kida} for $L_\infty/F_\infty$ into the cyclic degree-$p$ formula for $E_\infty/L_\infty$ gives
\begin{align*}
\lambda\big(K_{2q-2}(E_\infty)^{\varepsilon_q}\big)-\delta_q(E) &= p^k\Big(\lambda\big(K_{2q-2}(F_\infty)^{\varepsilon_q}\big)-\delta_q(F)\Big)\\
&\quad+\sum_{v\nmid p}\sum_{w'\mid v}\delta_{1-q,v}^\circ\Big[p\big(e(w'/v)-1\big)+\sum_{w\mid w'}\big(e(w/w')-1\big)\Big],
\end{align*}
which collapses to~\eqref{eq:kida} by~\eqref{eq:fiber-identity} in Lemma~\ref{lem:p-induction-prep}\textup{(ii)}. The wild-kernel formula~\eqref{eq:kidawk} follows in the same way, using the full local degree $d(w/v)$ at the $p$-adic places.
\end{proof}

\section*{Acknowledgments}

This work grew out of literature inquiries initiated during the graduation thesis of one of the authors. The authors wish to express their sincere gratitude to Professor Hourong Qin for his guidance and foundational insights into algebraic $K$-theory and Iwasawa invariants, and to colleagues in the number theory and arithmetic geometry seminars for many stimulating discussions. 

\section*{Funding}
This work was supported by grants 12231009 and 11971224 of the National Natural Science Foundation of China.

% ============================================================================

\end{document}